\documentclass[11pt]{article}
\newcommand{\arxivlayout}{}
\usepackage{fontspec}
\usepackage{indentfirst}
\usepackage{amsmath,amssymb,amsthm,mathtools}
\allowdisplaybreaks
\numberwithin{equation}{section}
\usepackage{graphicx,placeins,caption}
\graphicspath{{figures/}}
\usepackage{array,multirow,booktabs,tabularx}
\usepackage{pgffor}
\usepackage{algorithm,algpseudocode}
\algrenewcommand{\algorithmicrequire}{\textbf{Input:}}
\algrenewcommand{\algorithmicensure}{\textbf{Output:}}
\algrenewcommand{\algorithmiccomment}[1]{\hfill{\footnotesize$\triangleright$~#1}}
\usepackage[runin]{abstract}
\AtBeginDocument{\setlength{\absparindent}{0pt}}
\abslabeldelim{.}
\usepackage{needspace}
\usepackage{chngcntr}
\usepackage{etoolbox}
\apptocmd{\thebibliography}{%
  \setlength{\itemsep}{2pt plus 1pt minus 0.5pt}%
  \setlength{\parsep}{0pt}%
}{}{\PackageError{paper5}{Cannot set bibliography spacing}{}}
\counterwithin{figure}{section}
\counterwithin{table}{section}
\counterwithin{algorithm}{section}
\usepackage{xurl}
\usepackage[hidelinks,hyperfootnotes=false]{hyperref}
\makeatletter
\renewcommand{\theHALG@line}{\thealgorithm.\arabic{ALG@line}}
\makeatother
\hypersetup{
  pdftitle={Nonlinear Davidson with Chebyshev Correction for Dispersive Anisotropic Maxwell Eigenproblems},
  pdfauthor={Chenhao Jin and Hehu Xie}
}

\makeatletter
\def\@paperfunding{}
\newcommand{\paperfunding}[1]{\gdef\@paperfunding{#1}}
\newcommand{\fundingmark}{%
  \ifdefempty{\@paperfunding}{}{\textsuperscript{$\star$}}%
}
\newcommand{\blfootnotetext}[2]{%
  \begingroup
  \renewcommand{\thefootnote}{}%
  \long\def\@makefntext##1{\parindent 1em\noindent\hb@xt@1.6em{\hss\ifstrempty{#1}{}{\textsuperscript{#1}\,}}##1}%
  \footnotetext{#2}%
  \endgroup
}
\newcommand{\firstpagefootnotes}{%
  \ifdefempty{\@paperfunding}{}{%
    \blfootnotetext{$\star$}{\@paperfunding}%
  }%
  \blfootnotetext{a}{SKLMS, Academy of Mathematics and Systems Science, Chinese Academy of Sciences, No.~55 Zhongguancun Donglu, Beijing 100190, China.}%
  \blfootnotetext{b}{School of Mathematical Sciences, University of Chinese Academy of Sciences, Beijing 100049, China.}%
  \blfootnotetext{$*$}{Corresponding author.}%
  \blfootnotetext{}{\textit{E-mail addresses:} \href{mailto:chjin@amss.ac.cn}{\nolinkurl{chjin@amss.ac.cn}} (C.~Jin), \href{mailto:hhxie@lsec.cc.ac.cn}{\nolinkurl{hhxie@lsec.cc.ac.cn}} (H.~Xie).}%
}
\makeatother

\author{Chenhao Jin\textsuperscript{a},\enspace Hehu Xie\textsuperscript{a,b,$*$}}

\theoremstyle{plain}
\newtheorem{theorem}{Theorem}[section]
\newtheorem{lemma}{Lemma}[section]
\newtheorem{proposition}{Proposition}[section]
\newtheorem{corollary}{Corollary}[section]

\theoremstyle{definition}

\theoremstyle{remark}

\foreach \x in {A,...,Z}{
  \expandafter\xdef\csname \x cal\endcsname{{\noexpand\mathcal{\x}}}
  \expandafter\xdef\csname \x bf\endcsname{{\noexpand\mathbf{\x}}}
  \expandafter\xdef\csname \x bb\endcsname{{\noexpand\mathbb{\x}}}
}

\renewcommand{\vec}[1]{\boldsymbol{#1}}
\newcommand{\wnk}{\vec{\mathrm{k}}}
\newcommand{\wnkk}{\mathrm{k}}
\newcommand{\conjT}{\dagger}
\newcommand{\T}{\top}
\newcommand{\imagunit}{\mathrm{i}}
\newcommand{\nev}{\mathrm{nev}}

\DeclareMathOperator{\tr}{tr}
\DeclareMathOperator{\rank}{rank}
\DeclareMathOperator{\diag}{diag}
\DeclareMathOperator{\orth}{orth}
\DeclareMathOperator{\im}{im}
\DeclareMathOperator{\spn}{span}
\DeclareMathOperator{\re}{Re}
\DeclareMathOperator{\Imag}{Im}

\newcommand{\norm}[1]{\left\lVert #1 \right\rVert}

\ifdefined\arxivlayout
  \usepackage[a4paper,margin=26.4mm,includefoot,footskip=0.80cm]{geometry}
\else
  \usepackage[
    a4paper,
    left=1.55cm,
    right=1.55cm,
    top=1.45cm,
    bottom=1.60cm,
    footskip=0.80cm
  ]{geometry}
  
\fi

\newcommand{\manuscriptdisplays}{%
  \setlength{\abovedisplayskip}{5pt plus 2pt minus 2pt}%
  \setlength{\belowdisplayskip}{5pt plus 2pt minus 2pt}%
  \setlength{\abovedisplayshortskip}{3pt plus 2pt minus 1pt}%
  \setlength{\belowdisplayshortskip}{3pt plus 2pt minus 1pt}%
}
\AddToHook{cmd/normalsize/after}{\manuscriptdisplays}
\manuscriptdisplays
\title{Nonlinear Davidson with Chebyshev Correction for Dispersive Anisotropic Maxwell Eigenproblems\fundingmark}
\date{}

\begin{document}

\maketitle
\firstpagefootnotes

\begin{abstract}
Branch-by-branch methods for computing photonic bands in dispersive anisotropic crystals repeatedly solve large Maxwell eigenproblems at frozen frequencies.
We propose a block nonlinear Davidson method that extracts several eigenfrequencies from a common search space and expands it with matrix-free Chebyshev field corrections.
We retain the frequency-dependent tensor in the projected nonlinear eigenproblem and the full Ritz residuals, while all branches share Chebyshev nodes determined by the $3\times3$ static inverse permittivity tensor and the background.
The degree-$d$ recurrence requires $d-1$ three-dimensional fast Fourier transform pairs per field and no inner products.
We bound the unshifted residual polynomial for one-sided interpolation and derive a local rate for the lowest simple Hermitian root in terms of the degree and the relative spectral gap.
A shift chosen separately for each Fourier mode keeps the polynomial bounded as the Bloch wave vector tends to zero.
In seven comparisons, the degrees selected by our runtime model gave speedups of $2.08$ to $4.67$ over direct preconditioning.
At a small nonzero Bloch wave vector, the method recovered all ten targets for each of eleven material models on five grids with up to 24 million degrees of freedom.
\end{abstract}

{\small\noindent\textbf{Keywords.}\enspace
Photonic crystals, dispersive anisotropic media, nonlinear eigenvalue problems, kernel compensation, nonlinear Davidson, Chebyshev correction.\par}

\section{Introduction}
\label{sec:intro}

Computing the photonic band structure of a dispersive anisotropic crystal requires several eigenfrequencies and linearly independent magnetic fields at each Bloch wave vector. On a three-dimensional Yee staggered grid, each field has $3N^3$ degrees of freedom (DoFs), and the discrete curl has a large kernel. Scalar Newton iteration with LOBPCG~\cite{paper3} and right-Rayleigh quasi-Newton iteration with generalized Davidson (QN~+~GD)~\cite{paper4} follow one frequency branch at a time. After each frequency update, these methods evaluate the inverse permittivity tensor $\eta(\omega)$ and solve another large frozen eigenproblem. Strong dispersion can slow the outer iteration even when the frozen problems are solved accurately.

Projecting the nonlinear eigenvalue problem (NEP) onto a common search space allows us to extract several frequencies from one orthonormal basis. Voss's nonlinear Arnoldi method~\cite{voss2004arnoldi} expands the basis with a preconditioned residual following Davidson's principle~\cite{davidson1975}. Liao et al.~\cite{liao2010nrrit} combine nonlinear Rayleigh--Ritz extraction with residual inverse iteration~\cite{neumaier1985}, and Xue~\cite{xue2018block} combines block preconditioning with harmonic projection and thick restart. For the dispersive Maxwell problem, we still need a field correction for each unconverged Ritz frequency.

Nonlinear Jacobi--Davidson (NJD)~\cite{betcke2004jd,voss2007jd} obtains this correction by linearizing the eigenvalue equation together with a normalization condition. The resulting systems depend on the individual Ritz frequencies and are generally non-Hermitian under one-sided Cross-DoF interpolation. When GMRES~\cite{saad1986gmres} solves these systems approximately, each inner step applies a frequency-dependent Maxwell operator and orthogonalizes a field of length $3N^3$ against an inner Krylov basis. A fixed-degree polynomial correction can avoid these inner orthogonalizations.

Polynomial preconditioning is well established for linear systems~\cite{johnson1983poly,saad1985poly}. In a Davidson method, however, a residual can have a very small component along the desired eigenvector. In Wu's Davidson tests on the 1138BUS matrix~\cite[Section~5.6]{wu1997preconditioned}, only one of $42$ polynomial choices recovered all five requested eigenpairs. Chebyshev--Davidson methods for symmetric eigenproblems~\cite{zhou2007cd,miao2020cd} filter Ritz vectors directly. Wang et al.~\cite{wang2025crs} combine such filtering with approximate Rayleigh quotient iteration. In our problem the Maxwell operator varies from branch to branch, and subtracting the squared Ritz frequency can make even a Hermitian operator indefinite. These two features complicate the choice of a common interval for polynomial approximation.

We construct a common polynomial using the mimetic discrete Fourier transform (DFT) and kernel-compensation framework of~\cite{paper2,paper4}. We retain $\eta(\omega)$ in the projected NEP and the full Ritz residuals, and freeze the tensor at $\eta(0)$ only in the field correction. Under the Hermitian order bounds on the discrete material matrix, the spectrum of the preconditioned static operator lies in an interval determined solely by $\eta(0)$ and the background. For one-sided interpolation, we give conditions under which the numerical range lies in an ellipse with the same interval endpoints as foci. We can thus choose one set of Chebyshev nodes and allow each branch to use its own shift. Our main contributions are as follows.
\begin{itemize}
\item We construct a block nonlinear Davidson iteration in which all active branches share a matrix-free Chebyshev recurrence. A degree-$d$ correction uses $d-1$ three-dimensional fast Fourier transform (FFT) pairs per active field and no vector inner products. We derive the relation between the corrected trial field and a filtered Ritz vector.
\item We bound the norm of the change in the preconditioned Maxwell operator by $\norm{\eta(\omega)-\eta(0)}_2$. A Faber--Chebyshev estimate controls the unshifted residual polynomial for one-sided interpolation. Near a simple eigenfrequency, we relate the trial residual to the next Ritz residual. For the lowest simple Hermitian root, the rate estimate separates the degree dependence from the relative spectral gap.
\item On an optical branch of a simple cubic lattice, full shifting amplifies the residual polynomial norm as $\norm{\wnk}_2^{-2d}$ when the Bloch wave vector $\wnk$ tends to zero. We use the Fourier blocks of the preconditioner to select a shift for each mode that keeps the polynomial bounded without additional FFTs.
\item We derive separate models for choosing the degree to minimize FFT work and runtime. The runtime model predicts five of the seven measured minima. At the predicted degrees, nonlinear Davidson reduces runtime by $29\%$--$46\%$ relative to NJD in six ten-target comparisons.
\end{itemize}

Section~\ref{sec:discretization} derives the matrix-free Maxwell NEP and the preconditioner. Section~\ref{sec:solver} develops the block iteration, analyzes the field corrections and derives the shift and degree choices. Section~\ref{sec:experiments} tests these choices and compares the resulting method with NJD and QN~+~GD. Section~\ref{sec:conclusion} summarizes our conclusions.

\section{Discretization, Matrix-Free Cross-DoF,\texorpdfstring{\newline}{ }and Kernel Compensation}
\label{sec:discretization}

We extend the staggered-grid discretization of~\cite{paper2,paper4} to frequency-dependent anisotropic tensors. The Cross-DoF transfers in Section~\ref{subsec:disc:crossdof} bring the three curl components to a common edge midpoint. The Fourier representation in Section~\ref{subsec:disc:matrixfree} then separates the tensor from the geometry, and kernel compensation in Section~\ref{subsec:disc:kc-precond} yields a preconditioner that acts independently on each Fourier mode.

\subsection{Model problem and Yee staggered DoFs}
\label{subsec:disc:model}

The time-harmonic Maxwell eigenproblem is posed on the primitive cell
$$
\Omega:=\left\{\vec x=\sum_{i=1}^3 x_i\vec a_i : x_i\in[0,1],\; i=1,2,3\right\},
$$
where $\{\vec a_i\}_{i=1}^3$ is a basis of $\Rbb^3$. For a fixed real Bloch wave vector $\wnk=(\wnkk_1,\wnkk_2,\wnkk_3)^\T$, the original magnetic field satisfies the quasi-periodic condition $\vec H^{\mathrm{qp}}(\vec x+\vec a_i)=\exp(\imagunit\wnk\cdot\vec a_i)\vec H^{\mathrm{qp}}(\vec x)$. Applying the unitary Bloch phase transformation $\vec H(\vec x):=\exp(-\imagunit\wnk\cdot\vec x)\vec H^{\mathrm{qp}}(\vec x)$ converts the boundary condition to strict periodicity and replaces $\nabla$ by $\nabla_{\wnk}:=\nabla+\imagunit\wnk$, giving the magnetic-field formulation
\begin{align}
\label{eq:disc:pde}
\left\{
\begin{aligned}
\nabla_{\wnk}\times\varepsilon^{-1}(\vec x,\omega)\nabla_{\wnk}\times\vec H &= \omega^2\vec H && \text{in }\Omega,\\
\nabla_{\wnk}\cdot\vec H &= 0 && \text{in }\Omega,\\
\vec H(\vec x+\vec a_i) &= \vec H(\vec x), && i=1,2,3.
\end{aligned}
\right.
\end{align}
The spatially periodic inverse permittivity tensor $\varepsilon^{-1}(\vec x,\omega)$ is piecewise defined on $\Omega$ by
\begin{align}
\label{eq:disc:piecewise}
\varepsilon^{-1}(\vec x,\omega)=
\begin{cases}
\eta(\omega), & \vec x\in\Omega_1,\\
I_3, & \vec x\in\Omega\setminus\Omega_1,
\end{cases}
\end{align}
where $\Omega_1\subset\Omega$ is the material subregion and $\eta:\Omega_{\mathrm{sol}}\to\Cbb^{3\times3}$ is holomorphic on a pole-free frequency region $\Omega_{\mathrm{sol}}\subset\Cbb$. We assume that $\eta(\omega)=(\eta_{ij}(\omega))_{1\le i,j\le3}$ is strictly accretive on $\Omega_{\mathrm{sol}}$.

For materials with fixed orthogonal principal subspaces, we denote the corresponding orthogonal projectors by $P_q$ and the distinct principal permittivities by $\varepsilon_q(\omega)$. The inverse tensor in~\eqref{eq:disc:piecewise} has the expansion
\begin{align}
\label{display:disc:principal-tensor}
\begin{aligned}
\eta(\omega)&=\sum_{q=1}^r\eta_q(\omega)P_q,\qquad
\eta_q(\omega)=\frac{1}{\varepsilon_q(\omega)},\\
P_q^\conjT&=P_q,\qquad P_qP_\ell=\delta_{q\ell}P_q,\qquad
\sum_{q=1}^rP_q=I_3.
\end{aligned}
\end{align}
Here, $r$ takes the values $1$, $2$, and $3$ for isotropic, uniaxial, and biaxial materials, respectively. As a simple example, we consider a uniaxial crystal with unit optic axis $\vec c$. The projectors in~\eqref{display:disc:principal-tensor} onto the plane normal to $\vec c$ and onto the axis are
\begin{align}
\label{display:disc:uniaxial}
P_1=I_3-\vec c\vec c^\conjT,\qquad P_2=\vec c\vec c^\conjT.
\end{align}

We divide each lattice direction into $N$ equal intervals and take $h=1/N$. The vertex $(i,j,k)$ represents $h(i\vec a_1+j\vec a_2+k\vec a_3)$. The indices $1\le i,j,k\le N$ are periodic. On Yee's staggered grid~\cite{yee1966}, the electric field $\vec E=(E^1,E^2,E^3)^\T$ has edge DoFs, the magnetic field $\vec H=(H^1,H^2,H^3)^\T$ has face DoFs, and $\psi=\nabla_{\wnk}\cdot\vec H$ has volume DoFs. Following~\cite[Section~2.1]{paper2}, we write
\begin{align}
\label{display:disc:yee-dofs}
\begin{aligned}
\vec E_h&=\bigl(E^1_{i-\frac12,j,k},\,E^2_{i,j-\frac12,k},\,E^3_{i,j,k-\frac12}\bigr)_{i,j,k}^{\T}
\in\Ecal_h\simeq\Cbb^{3N^3},\\
\vec H_h&=\bigl(H^1_{i,j-\frac12,k-\frac12},\,H^2_{i-\frac12,j,k-\frac12},\,H^3_{i-\frac12,j-\frac12,k}\bigr)_{i,j,k}^{\T}
\in\Fcal_h\simeq\Cbb^{3N^3},\\
\vec\psi_h&=\bigl(\psi_{i-\frac12,j-\frac12,k-\frac12}\bigr)_{i,j,k}\in\Vcal_h\simeq\Cbb^{N^3}.
\end{aligned}
\end{align}
We stack the components in the order of~\eqref{display:disc:yee-dofs}, with $i$ varying fastest in each component. The subscripts give the centers of the edges, faces and cells. On a Cartesian grid we compare the DoFs with the corresponding edge, face and volume averages. The outer curl, inner curl and divergence have the respective mappings~\cite{paper2,paper4}
\begin{align}
\label{display:disc:yee-maps}
\Acal:\Ecal_h\to\Fcal_h,\qquad
\Acal^\conjT:\Fcal_h\to\Ecal_h,\qquad
\Bcal:\Fcal_h\to\Vcal_h.
\end{align}

\subsection{Discrete circulant operators and high-order stencils}
\label{subsec:disc:operators}

Periodicity gives real circulant difference and averaging matrices $\Dbf_1$ and $\Dbf_0$, respectively. For the second-order Yee scheme~\cite{yee1966,paper2}, the weights on offsets $-1$ and $0$ are $(-1,1)/h$ and $(1,1)/2$, respectively.
For order $2k$ we differentiate or evaluate the interpolating polynomial through the $2k$ nearest samples at the midpoint~\cite{fornberg1988,paper2}. For $k=2$, the weights on offsets $-2$, $-1$, $0$ and $1$ are $(1,-27,27,-1)/(24h)$ and $(-1,9,9,-1)/16$, respectively.

The Kronecker products follow the grid numbering in~\eqref{display:disc:yee-dofs}. We define
$$
\Dcal_{s,1}:=I_{N^2}\otimes\Dbf_s,\qquad
\Dcal_{s,2}:=I_N\otimes\Dbf_s\otimes I_N,\qquad
\Dcal_{s,3}:=\Dbf_s\otimes I_{N^2},
\qquad s\in\{0,1\}.
$$
For a general primitive cell, we write $\Abf=(\vec a_1,\vec a_2,\vec a_3)$ and $b_{ij}=(\Abf^{-1})_{ij}$. The map $\vec x\mapsto\Abf^{-1}\vec x$ gives the coordinates in the unit cube. The directional Bloch derivative blocks are~\cite{paper2,paper4}
\begin{align}
\label{eq:disc:bloch-deriv}
\Dcal_i:=\sum_{j=1}^3 b_{ji}\Dcal_{1,j}+\imagunit\wnkk_i\Dcal_{0,i},\qquad i=1,2,3,
\end{align}
and the discrete outer curl $\Acal\in\Cbb^{3N^3\times3N^3}$ and discrete divergence $\Bcal\in\Cbb^{N^3\times3N^3}$ take the block form
\begin{align}
\label{eq:disc:curl-div}
\Acal:=
\begin{pmatrix}
0 & -\Dcal_3 & \Dcal_2\\
\Dcal_3 & 0 & -\Dcal_1\\
-\Dcal_2 & \Dcal_1 & 0
\end{pmatrix},
\qquad
\Bcal:=
\begin{pmatrix}
\Dcal_1 & \Dcal_2 & \Dcal_3
\end{pmatrix}.
\end{align}
The directional blocks and their adjoints commute because the circulant factors share a Fourier basis. Block multiplication in~\eqref{eq:disc:curl-div} therefore gives~\cite{paper2,paper4}
\begin{align}
\label{eq:disc:complex}
\Bcal\Acal=0,\qquad
\Acal^\conjT\Bcal^\conjT=0,\qquad
\Acal\Acal^\conjT+\Bcal^\conjT\Bcal=\diag(\Lcal,\Lcal,\Lcal),\qquad
\Lcal:=\sum_{i=1}^3\Dcal_i^\conjT\Dcal_i.
\end{align}

\subsection{Anisotropic Cross-DoF discretization of \texorpdfstring{$\Mcal_\eta(\omega)$}{M\_eta(omega)}}
\label{subsec:disc:crossdof}

For $\omega\ne0$ and the time dependence $\exp(\imagunit\omega t)$, we construct the edge DoFs $\vec E_h$ of $\vec E$ in~\eqref{display:disc:yee-dofs} from the magnetic field by
\begin{align}
\label{display:disc:electric-field}
\begin{aligned}
\imagunit\omega\vec E&=\varepsilon^{-1}(\vec x,\omega)\nabla_{\wnk}\times\vec H,\\
\imagunit\omega\vec E_h&=\Mcal_\eta(\omega)\Acal^\conjT\vec H_h.
\end{aligned}
\end{align}
Following~\cite{paper4}, we evaluate the characteristic function of $\Omega_1$ at the Yee edge centers. We define the diagonal matrices $\Mcal_1$ and $\Mcal_0$ in $\Rbb^{3N^3\times3N^3}$ by
\begin{align}
\label{eq:disc:masks}
(\Mcal_1)_{\beta\beta}:=
\begin{cases}
1, & \text{the center of the }\beta\text{-th edge lies in }\Omega_1,\\
0, & \text{otherwise},
\end{cases}
\qquad
\Mcal_0:=I_{3N^3}-\Mcal_1.
\end{align}
For $\eta(\omega)=\eta_1(\omega)I_3$, we have $\Mcal_\eta(\omega)=\Mcal_0+\eta_1(\omega)\Mcal_1$~\cite{paper4}. For an anisotropic material we illustrate the Cross-DoF interpolation~\cite[Section~3.2.2]{paper2} on a material $x$-edge. We denote its midpoint by $\vec x=h(i-\tfrac12,j,k)^\T$ in Cartesian coordinates. For the original interpolation,~\eqref{display:disc:electric-field} gives
\begin{align}
\label{display:disc:electric-row}
\imagunit\omega E^1_{i-\frac12,j,k}
=\eta_{11}(\omega)(\Acal^\conjT\vec H_h)^1_{i-\frac12,j,k}
+\sum_{q=2}^3\eta_{1q}(\omega)
\bigl(\Dcal_{0,1}\Dcal_{0,q}^\T(\Acal^\conjT\vec H_h)^q\bigr)_{i-\frac12,j,k}.
\end{align}
The transpose $\Dcal_{0,2}^\T$ interpolates from $j-\tfrac12$ to $j$, and $\Dcal_{0,1}$ interpolates from $i$ to $i-\tfrac12$. We analyze this transfer separately from the inner curl in~\eqref{display:disc:yee-maps}. In the following interpolation formulas, subscripts on $\nabla_{\wnk}\times\vec H$ denote exact midpoint samples. For a smooth field, the two-point rule in each direction gives
\begin{align*}
(\nabla_{\wnk}\times\vec H)^2(\vec x)
&=\tfrac14\sum_{a,b\in\{-1,0\}}(\nabla_{\wnk}\times\vec H)^2_{i+a,j+b+\frac12,k}+O(h^2).
\end{align*}
For the four-point rule, the weights $(w_{-2},w_{-1},w_0,w_1)=(-1,9,9,-1)/16$ satisfy $w_{-1-b}=w_b$. The transpose therefore gives the same weights in the second direction. If $(\nabla_{\wnk}\times\vec H)^2$ is $C^4$ on the stencil, we obtain
\begin{align}
\label{display:disc:four-point-transfer}
(\nabla_{\wnk}\times\vec H)^2(\vec x)
=\sum_{a,b=-2}^{1}w_aw_b(\nabla_{\wnk}\times\vec H)^2_{i+a,j+b+\frac12,k}+O(h^4).
\end{align}
The discrete transfer in~\eqref{display:disc:electric-row} uses the samples of $\Acal^\conjT\vec H_h$ in place of the exact values. Permuting the coordinates in~\eqref{display:disc:electric-row} and applying~\eqref{eq:disc:masks} at the target edge give the original one-sided discretization
\begin{align}
\label{eq:disc:meta-onesided}
\begin{aligned}
(\Mcal_\eta(\omega))_{ii}&=(\Mcal_0)_{ii}+\eta_{ii}(\omega)(\Mcal_1)_{ii},\\
(\Mcal_\eta(\omega))_{ij}&=\eta_{ij}(\omega)(\Mcal_1)_{ii}\Dcal_{0,i}\Dcal_{0,j}^\T,\qquad i\ne j.
\end{aligned}
\end{align}
For Hermitian $\eta(\omega)$, the Hermitian part of~\eqref{eq:disc:meta-onesided} gives the symmetrized interpolation in~\cite{paper2}. Its off-diagonal blocks average the transfers with the mask applied at the target and at the source. For the two-point rule and $0\prec\eta(\omega)\preceq I_3$, this Hermitian part is positive definite if $\eta(\omega)$ is strictly diagonally dominant or has a zero off-diagonal entry~\cite[Propositions~3.8 and~3.10]{paper2}. For non-Hermitian $\eta(\omega)$, we assume that $\Mcal_\eta(\omega)$ is strictly accretive.

We use the original transfers for the three-dimensional calculations. For the layered interface tests in Section~\ref{subsec:experiments:accuracy}, we also consider a same-side rule. A jump in the curl can give an $O(1)$ error if the stencil crosses the interface. We retain~\eqref{display:disc:four-point-transfer} when all sixteen midpoints lie in $\Omega_1$. Otherwise we average the central material samples. For a smooth material trace and a nonempty set $\Ical_{12}$, this gives
\begin{align}
\label{display:disc:same-side-transfer}
\begin{aligned}
\Ical_{12}&=\bigl\{(a,b)\in\{-1,0\}^2:h(i+a,j+b+\tfrac12,k)^\T\in\Omega_1\bigr\},\\
(\nabla_{\wnk}\times\vec H)^2(\vec x)
&=\frac{1}{|\Ical_{12}|}\sum_{(a,b)\in\Ical_{12}}(\nabla_{\wnk}\times\vec H)^2_{i+a,j+b+\frac12,k}+O(h).
\end{aligned}
\end{align}
If $\Ical_{12}$ is empty, we use the nearest material $y$-edge, which we assume lies within periodic distance $O(h)$ of $\vec x$. The other five transfers follow by permutation.

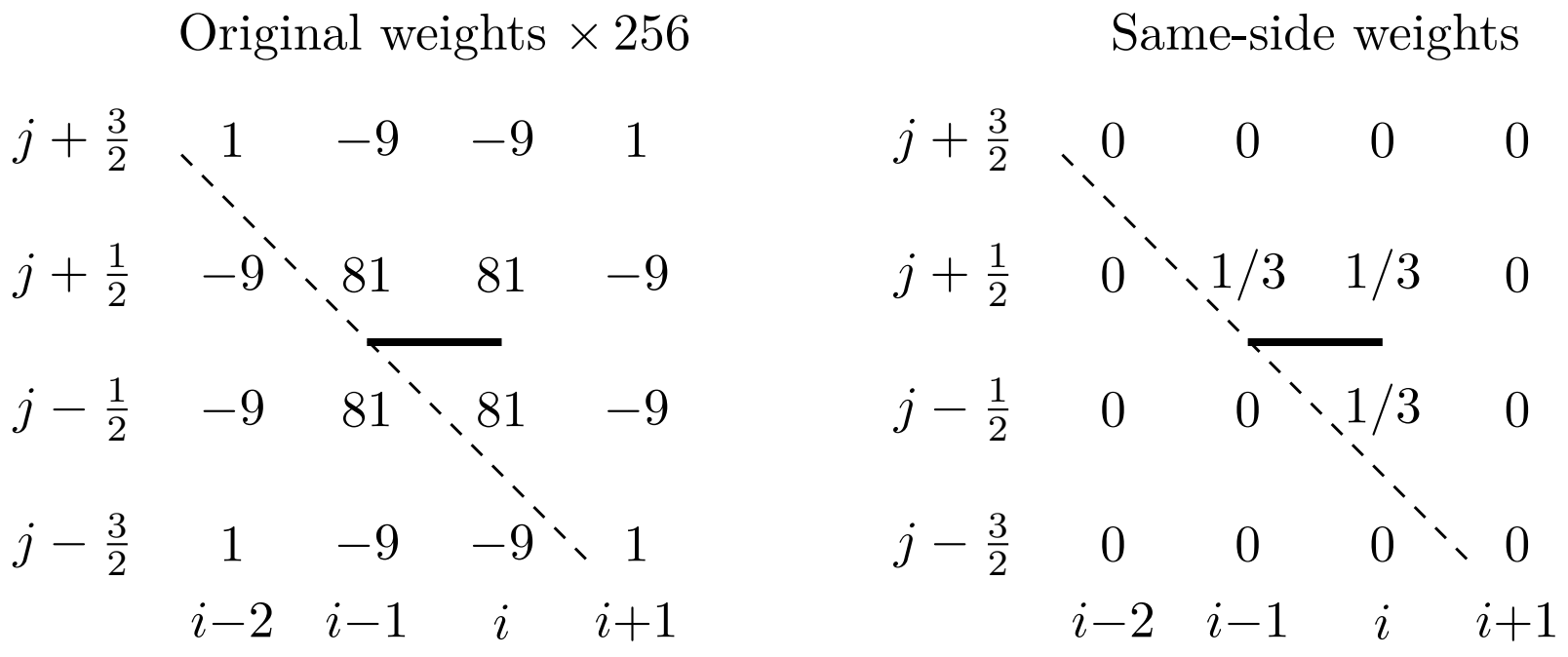
\begin{figure}[!htbp]
\centering
\setlength{\unitlength}{1pt}
\newcommand{\edgegrid}{%
\thinlines
\multiput(-10,75)(4,-4){20}{\rotatebox{-45}{\rule{2.9pt}{0.55pt}}}
\linethickness{1.5pt}\put(26,39){\line(1,0){26}}\thinlines
\put(0,-15){\makebox(0,0){$i{-}2$}}\put(26,-15){\makebox(0,0){$i{-}1$}}
\put(52,-15){\makebox(0,0){$i$}}\put(78,-15){\makebox(0,0){$i{+}1$}}}
\newcommand{\edgerow}[5]{%
\put(-19,#1){\makebox(0,0)[r]{$j#2$}}
\put(0,#1){\makebox(0,0){$#3$}}\put(26,#1){\makebox(0,0){$#4$}}\put(52,#1){\makebox(0,0){$#5$}}}
\small
\begin{picture}(300,126)(-47,-23)
\edgegrid
\put(39,98){\makebox(0,0){Original weights $\times\,256$}}
\edgerow{78}{+\frac32}{1}{-9}{-9}\put(78,78){\makebox(0,0){$1$}}
\edgerow{52}{+\frac12}{-9}{81}{81}\put(78,52){\makebox(0,0){$-9$}}
\edgerow{26}{-\frac12}{-9}{81}{81}\put(78,26){\makebox(0,0){$-9$}}
\edgerow{0}{-\frac32}{1}{-9}{-9}\put(78,0){\makebox(0,0){$1$}}
\put(170,0){\begin{picture}(0,0)
\edgegrid
\put(39,98){\makebox(0,0){Same-side weights}}
\edgerow{78}{+\frac32}{0}{0}{0}\put(78,78){\makebox(0,0){$0$}}
\edgerow{52}{+\frac12}{0}{1/3}{1/3}\put(78,52){\makebox(0,0){$0$}}
\edgerow{26}{-\frac12}{0}{0}{1/3}\put(78,26){\makebox(0,0){$0$}}
\edgerow{0}{-\frac32}{0}{0}{0}\put(78,0){\makebox(0,0){$0$}}
\end{picture}}
\end{picture}
\caption{Transfer to the marked $x$-edge from $y$-edges. The material lies above the dashed line.}
\label{fig:disc:edge-weights}
\end{figure}

Figure~\ref{fig:disc:edge-weights} shows a target at $x_1+x_2=h/2$ next to the planar interface $x_1+x_2=0$. The three diagonals on the vacuum side have total weights $(-9+81-9)/256$, $(-9-9)/256$ and $1/256$. The three central material samples have mean displacement $(h/6,h/6,0)^\T$ from $\vec x$. Taylor expansion of~\eqref{display:disc:same-side-transfer} gives
\begin{align}
\label{display:disc:three-edges}
\begin{aligned}
\frac{1}{3}\sum_{(a,b)\in\Ical_{12}}(\nabla_{\wnk}\times\vec H)^2_{i+a,j+b+\frac12,k}
&=(\nabla_{\wnk}\times\vec H)^2(\vec x)\\
&\quad+\frac{h}{6}(\partial_1+\partial_2)(\nabla_{\wnk}\times\vec H)^2(\vec x)+O(h^2).
\end{aligned}
\end{align}

\FloatBarrier
For either interpolation, the discrete Maxwell problem corresponding to~\eqref{eq:disc:pde} is
\begin{align}
\label{eq:disc:grid-nep}
\left\{
\begin{aligned}
\bigl(\Acal\Mcal_\eta(\omega)\Acal^\conjT\bigr)\vec H_h &= \omega^2\vec H_h,\\
\Bcal\vec H_h &= \vec 0.
\end{aligned}
\right.
\end{align}
The following proposition compares $E^1_{i-\frac12,j,k}$ with the average of $E^1$ along its edge.

\begin{proposition}
\label{prop:disc:same-side}
We assume that on the unit cube $\Omega$ the interface $\partial\Omega_1$ consists of finitely many compact Lipschitz patches and that each material $x$-edge lies in $\Omega_1$ except possibly at its endpoints. For fixed $\omega\ne0$, we assume further that $\nabla_{\wnk}\times\vec H$ is bounded and admits a uniformly bounded $C^2$ extension from $\Omega_1$ over each stencil. If $\Acal^\conjT\vec H_h$ in~\eqref{display:disc:electric-field} is replaced by exact curl samples at the edge midpoints, then
\begin{align}
\label{display:disc:interpolation-error}
h^3\sum_{\text{material }x\text{-edges}}
\left|E^1_{i-\frac12,j,k}
-\frac1h\int_{(i-1)h}^{ih}E^1(x,jh,kh)\,\mathrm dx\right|
=\begin{cases}
O(h),&\text{original interpolation},\\
O(h^2),&\text{same-side interpolation}.
\end{cases}
\end{align}
The bounds persist for midpoint errors in $\Acal^\conjT\vec H_h$ of order $O(h^2)$ in the same weighted $\ell^1$ norm.
\end{proposition}
\begin{proof}
On a material edge, $\imagunit\omega E^1=\sum_{q=1}^3\eta_{1q}(\omega)(\nabla_{\wnk}\times\vec H)^q$. The assumed extension gives a uniform $C^2$ bound on the material trace of $E^1$. Thus the midpoint rule gives
$$
\frac1h\int_{(i-1)h}^{ih}E^1(x,jh,kh)\,\mathrm dx
=E^1\bigl((i-\tfrac12)h,jh,kh\bigr)+O(h^2).
$$
The first curl component is sampled at the target. For the second and third components, both rules reproduce affine functions on complete material stencils, with error $O(h^2)$. Each compact Lipschitz patch has an $O(h)$ neighborhood of volume $O(h)$. The disjoint grid cells centered on the affected $x$-edges lie in such a layer of slightly larger width, so at most $O(h^{-2})$ rows meet the interface. Bounded curl samples give an $O(1)$ error in each original row there. Each modified row averages material samples within $O(h)$ of the target, including the single sample used when the central set is empty. Taylor expansion on the material side gives an $O(h)$ error as in~\eqref{display:disc:three-edges}. The respective bounds in~\eqref{display:disc:interpolation-error} follow from
$$
O(h^2)+h^3 O(h^{-2})O(1)=O(h),\qquad
O(h^2)+h^3 O(h^{-2})O(h)=O(h^2).
$$
Each sample contributes to a bounded number of rows within distance $O(h)$ and all weights are uniformly bounded. The absolute column sums of the transfer matrices are therefore bounded independently of $h$. Multiplication by the fixed coefficients $\eta_{1q}(\omega)/(\imagunit\omega)$ preserves the $O(h^2)$ bound on the weighted $\ell^1$ error.
\end{proof}
If the interface cuts the interior of an edge, its midpoint value can differ from the average by $O(1)$. Section~\ref{subsec:experiments:accuracy} tests the computed eigenfields without assuming an order for $\Acal^\conjT\vec H_h$.

\subsection{Matrix-free DFT representation and derivatives}
\label{subsec:disc:matrixfree}

We use the unitary DFT matrix $\Fbf\in\Cbb^{N\times N}$ with entries $(\Fbf)_{pq}=N^{-1/2}\zeta_N^{(p-1)(q-1)}$, where $\zeta_N:=\exp(2\pi\imagunit/N)$. Its three-dimensional and vector-valued forms are~\cite{paper2,paper4}
$$
\Fcal:=\Fbf\otimes\Fbf\otimes\Fbf,\qquad
\Fcal_3:=\diag(\Fcal,\Fcal,\Fcal),
$$
where $\Fcal_3$ maps Fourier coefficients to grid values. The circulant structure of the difference and interpolation matrices gives the diagonal matrices
\begin{align}
\label{eq:disc:lambda}
\Lambda_{s,i}:=\Fcal^\conjT\Dcal_{s,i}\Fcal,\qquad
\Lambda_i:=\Fcal^\conjT\Dcal_i\Fcal,
\qquad s\in\{0,1\},\quad i=1,2,3.
\end{align}
Consequently, the discrete curl and divergence penalty admit the exact Fourier factorizations $\Acal=\Fcal_3\Kcal_\Acal\Fcal_3^\conjT$ and $\Bcal^\conjT\Bcal=\Fcal_3\Kcal_\Bcal\Fcal_3^\conjT$, with $3\times3$ diagonal-block Fourier symbols
\begin{align}
\label{eq:disc:ka-kb}
\Kcal_\Acal:=
\begin{pmatrix}
0 & -\Lambda_3 & \Lambda_2\\
\Lambda_3 & 0 & -\Lambda_1\\
-\Lambda_2 & \Lambda_1 & 0
\end{pmatrix},
\qquad
\Kcal_\Bcal:=
\begin{pmatrix}
\Lambda_1^\conjT\\
\Lambda_2^\conjT\\
\Lambda_3^\conjT
\end{pmatrix}
\begin{pmatrix}
\Lambda_1 & \Lambda_2 & \Lambda_3
\end{pmatrix}.
\end{align}
In Fourier coordinates, the complex and Laplacian identities~\eqref{eq:disc:complex} become
\begin{align}
\label{eq:disc:fourier-complex}
\Kcal_\Bcal\Kcal_\Acal=0,\qquad
\Kcal_\Acal^\conjT\Kcal_\Bcal=0,\qquad
\Kcal_\Acal\Kcal_\Acal^\conjT+\Kcal_\Bcal=I_3\otimes\left(\sum_{i=1}^3\Lambda_i^\conjT\Lambda_i\right).
\end{align}

We define the Fourier representations of $\Mcal_0$ and $\Mcal_1$ by
\begin{align}
\label{eq:disc:mhat}
\widehat{\Mcal}_j:=\Fcal_3^\conjT\Mcal_j\Fcal_3 \quad (j=0,1),
\qquad \widehat{\Mcal}_0+\widehat{\Mcal}_1=I_{3N^3}.
\end{align}
For the circulant transfers in~\eqref{eq:disc:meta-onesided}, we define the linear map $\Rcal:\Cbb^{3\times3}\to\Cbb^{3N^3\times3N^3}$ by
\begin{align}
\label{eq:disc:rmap}
(\Rcal(\eta))_{ii}:=\eta_{ii}I_{N^3},\qquad
(\Rcal(\eta))_{ij}:=\eta_{ij}\Lambda_{0,i}\Lambda_{0,j}^\conjT
\qquad (i\ne j).
\end{align}
The geometry enters only through the masks. Combining~\eqref{eq:disc:meta-onesided},~\eqref{eq:disc:lambda} and~\eqref{eq:disc:rmap}, we obtain
\begin{align}
\label{eq:disc:material-fourier}
\Fcal_3^\conjT\Mcal_\eta(\omega)\Fcal_3
=\widehat{\Mcal}_0+\widehat{\Mcal}_1\Rcal(\eta(\omega))
=I_{3N^3}+\widehat{\Mcal}_1\bigl(\Rcal(\eta(\omega))-I_{3N^3}\bigr).
\end{align}
In~\eqref{eq:disc:material-fourier}, $\Rcal(\eta(\omega))$ acts pointwise. The one-sided form uses one three-component FFT pair per field for $\widehat{\Mcal}_1$. The symmetrized form in~\cite{paper2} generally requires two. Linearity gives
$$
\Fcal_3^\conjT\frac{\mathrm d^\ell\Mcal_\eta(\omega)}{\mathrm d\omega^\ell}\Fcal_3
=\widehat{\Mcal}_1\Rcal\bigl(\eta^{(\ell)}(\omega)\bigr),
\qquad \ell=1,2,\ldots.
$$

For same-side interpolation we apply $\Fcal_3$, evaluate the modified rows on the grid and apply $\Fcal_3^\conjT$. The transfers are no longer circulant, but only $\eta(\omega)$ depends on frequency.

\subsection{Kernel compensation and the preconditioner \texorpdfstring{$\Kcal_\Pcal$}{K\_P}}
\label{subsec:disc:kc-precond}

For the original interpolation, changing variables to magnetic Fourier coefficients $\vec x:=\Fcal_3^\conjT\vec H_h$ and adding the divergence penalty $\gamma\Kcal_\Bcal$ ($\gamma\ge0$) yields the unified matrix-free Maxwell NEP
\begin{align}
\label{display:model:nep}
\Kcal_\gamma(\omega):=\Kcal_\Acal\bigl[\widehat{\Mcal}_0+\widehat{\Mcal}_1\Rcal(\eta(\omega))\bigr]\Kcal_\Acal^\conjT+\gamma\Kcal_\Bcal
\quad (\gamma\ge0),
\qquad
\Kcal_\gamma(\omega)\vec x=\omega^2\vec x,
\end{align}
with frequency derivatives $\Kcal_\gamma^{(\ell)}(\omega)=\Kcal_\Acal\widehat{\Mcal}_1\Rcal(\eta^{(\ell)}(\omega))\Kcal_\Acal^\conjT$. Setting $\gamma=0$ together with the constraint $\Kcal_\Bcal\vec x=\vec 0$ recovers the physical problem~\eqref{eq:disc:grid-nep}.

For kernel compensation we use the orthogonal decomposition in~\cite[Sections~3.1--3.3]{paper4},
\begin{align}
\label{display:model:space-split}
\Cbb^{3N^3}=\Vcal_\Acal\oplus\Vcal_\Bcal\oplus\Vcal_0,
\qquad
\Vcal_\Acal:=\im(\Kcal_\Acal),\quad
\Vcal_\Bcal:=\im(\Kcal_\Bcal),\quad
\Vcal_0:=\ker(\Kcal_\Acal^\conjT)\cap\ker(\Kcal_\Bcal).
\end{align}
We collect orthonormal bases of the spaces in~\eqref{display:model:space-split} in $\Ucal=(\Ucal_\Acal,\Ucal_\Bcal,\Ucal_0)$. By~\eqref{eq:disc:fourier-complex}, the operator $\Kcal_\Acal^\conjT$ annihilates $\Ucal_\Bcal$ and $\Ucal_0$, while $\Kcal_\Bcal$ annihilates $\Ucal_\Acal$ and $\Ucal_0$. We thus obtain the unitary block diagonalization of~\cite[Theorems~3.1 and~3.2]{paper4} for tensor coefficients,
\begin{align}
\label{eq:disc:unitary-diag}
\Ucal^\conjT\Kcal_\gamma(\omega)\Ucal
=\diag\bigl(\Ucal_\Acal^\conjT\Kcal_0(\omega)\Ucal_\Acal,\,
\gamma\Ucal_\Bcal^\conjT\Kcal_\Bcal\Ucal_\Bcal,\,0\bigr).
\end{align}
The last block is absent for $\wnk\ne\vec 0$. On the simple cubic lattice, the smallest positive eigenvalue $\lambda_1(\Kcal_\Bcal)$ is $\norm{\wnk}_2^2$ for $\wnk\ne\vec 0$ in the first Brillouin zone and exceeds $(2\pi\sin 1)^2$ for $\wnk=\vec 0$~\cite{paper2}. We use the penalty~\cite{paper2,paper4}
\begin{align}
\label{eq:disc:gamma}
\gamma=
\begin{cases}
4\pi^2, & \wnk=\vec 0\text{ or }\norm{\wnk}_2>1,\\
4\pi^2\norm{\wnk}_2^{-2}, & 0<\norm{\wnk}_2\le 1.
\end{cases}
\end{align}
For $0<|\omega|<2\pi$, the choice~\eqref{eq:disc:gamma} gives $\gamma\lambda_1(\Kcal_\Bcal)\ge4\pi^2>|\omega|^2$. Only the first block in~\eqref{eq:disc:unitary-diag} can contribute a root in this window; hence kernel compensation preserves the physical eigenpairs and their multiplicities.

Following~\cite{paper2,paper4}, we use the preconditioner
\begin{align}
\label{display:model:precond}
\Kcal_\Pcal:=\Kcal_\Acal\Kcal_\Acal^\conjT+\gamma\Kcal_\Bcal.
\end{align}
At $\wnk=\vec 0$, the constant fields belong to the kernel for every $\omega$. Earlier work adds $\delta I_{3N^3}$ with $\delta=(4\pi^2)^{-1}$ to both $\Kcal_\gamma(\omega)$ and $\Kcal_\Pcal$ and subtracts $\delta$ from the Ritz values~\cite{paper2,paper4}. For the positive frequencies in the band diagrams, we instead impose zero mean. This condition follows by taking the constant coefficient of~\eqref{eq:disc:grid-nep} at $\omega\ne0$. In what follows, we consider $\wnk\ne\vec 0$.

\section{Nonlinear Davidson with Chebyshev Correction}
\label{sec:solver}

We seek $\nev$ eigenpairs and retain up to $m$ Ritz pairs, with $m\ge\nev$, on a common orthonormal search basis $\Zcal\in\Cbb^{3N^3\times k}$ of width $k\le m_{\max}$. In Section~\ref{subsec:solver:derivations}, we reuse the projected material matrices to evaluate the local NEP at different frequencies. In Sections~\ref{subsec:solver:chebyshev} and~\ref{subsec:solver:comparison}, we use a common static operator to correct the resulting residuals. The analysis in Sections~\ref{subsec:solver:static-bounds}--\ref{subsec:solver:degree} relates the accuracy and cost of these corrections to the shift and the polynomial degree.

\subsection{Nonlinear Rayleigh--Ritz extraction}
\label{subsec:solver:derivations}

In~\cite{paper4} we prescribe $\omega$ and solve the frozen local eigenproblem $\Hcal(\omega)\vec y_j=\theta_j\vec y_j$. Here, the same basis must determine both the frequency and the field. We apply the nonlinear Rayleigh--Ritz principle of Liao et al.~\cite[Section~4, formulas~(10)--(11)]{liao2010nrrit} and Jia and Zheng~\cite[Algorithm~1.1]{jia2025rr} to~\eqref{display:model:nep}. The Ritz field belongs to $\spn(\Zcal)$ and its full residual is orthogonal to this space. Thus a unit vector $\vec y$ and a frequency $\omega$ must satisfy
$$
\vec x=\Zcal\vec y,\qquad
\Zcal^\conjT\Kcal_\gamma(\omega)\Zcal\vec y=\omega^2\Zcal^\conjT\Zcal\vec y.
$$
Since $\Zcal^\conjT\Zcal=I_k$, this condition gives the local NEP
\begin{align}
\label{display:solver:local-nep}
\Hcal(\omega)\vec y=\omega^2\vec y,\qquad
\Hcal(\omega):=\Zcal^\conjT\Wcal(\omega),\qquad
\Wcal(\omega):=\Kcal_\gamma(\omega)\Zcal.
\end{align}
For a regular local NEP, a Ritz frequency is a zero of $\det(\Hcal(\omega)-\omega^2 I_k)$ in the target window. Even for $k=1$ the scalar function can have several zeros. Each root uses its own $\Hcal(\omega_j)$ on the common basis $\Zcal$. We order the candidate roots by increasing $|\omega_j|$ and retain the first $m$ pairs, or all available pairs if fewer are found. At a repeated root, we retain linearly independent vectors. The vectors $\vec y_j$ need not be mutually orthogonal.

We compute the Ritz fields and their full residuals by
\begin{align}
\label{display:solver:ritz-residual}
\vec x_j:=\Zcal\vec y_j,\qquad
\vec r_j:=\Kcal_\gamma(\omega_j)\vec x_j-\omega_j^2\vec x_j
=\Wcal(\omega_j)\vec y_j-\omega_j^2\vec x_j.
\end{align}
The local residual is $\Zcal^\conjT\vec r_j=\Hcal(\omega_j)\vec y_j-\omega_j^2\vec y_j$. Even when it vanishes, $\Kcal_\gamma(\omega_j)\vec x_j$ can differ from $\omega_j^2\vec x_j$. We therefore use the full residual in~\eqref{display:solver:ritz-residual} both to test convergence and to expand the search basis.

Substitution of~\eqref{display:disc:principal-tensor} into~\eqref{display:model:nep}, together with the linearity of $\Rcal$ and $\Rcal(I_3)=I_{3N^3}$, gives the separation
\begin{align}
\label{eq:solver:separable}
\Kcal_\gamma(\omega)
=\Kcal_\Pcal+\sum_{q=1}^r\bigl(\eta_q(\omega)-1\bigr)\Kcal_\Acal\widehat{\Mcal}_1\Rcal(P_q)\Kcal_\Acal^\conjT.
\end{align}
Once the fixed terms in~\eqref{eq:solver:separable} have been projected, each evaluation of $\Hcal(\omega)$ and $\Hcal'(\omega)$ requires only scalar combinations of small matrices~\cite{voss2004arnoldi}. Thus the local root search requires no further FFTs. Together with $-\omega^2 I_{3N^3}$, the decomposition gives the split form supported by the NEP module of SLEPc~\cite{campos2021nep}. For the nonnormal tensor in~\eqref{display:materials:nonnormal}, the same separation uses $I_3$, $\vec c\vec c^\T$ and $\vec v\vec v^\T$ even when the two directions are not orthogonal.

We form all residuals in~\eqref{display:solver:ritz-residual} together. With $[\,\cdot\,]_j$ denoting column concatenation, substitution of~\eqref{eq:solver:separable} gives
\begin{align}
\label{display:solver:block-residual}
\begin{aligned}
[\vec r_j]_j
&=\Kcal_\Pcal[\vec x_j]_j-[\omega_j^2\vec x_j]_j\\
&\quad+\sum_{q=1}^r
\bigl(\Kcal_\Acal\widehat{\Mcal}_1\Rcal(P_q)\Kcal_\Acal^\conjT\Zcal\bigr)
\bigl[(\eta_q(\omega_j)-1)\vec y_j\bigr]_j.
\end{aligned}
\end{align}
For each $q$ in~\eqref{display:solver:block-residual}, we scale the columns of the local coefficient matrix before multiplying by the stored material actions. The resulting block contains the full residual of each Ritz pair at its own frequency.

\subsection{Construction of the Chebyshev correction}
\label{subsec:solver:chebyshev}

We denote by $\Ical$ the indices of the unconverged Ritz pairs selected for expansion. To correct these residuals together, we freeze the tensor at $\eta(0)$ in the correction operator and retain the full residual~\eqref{display:solver:ritz-residual} on the right-hand side. Each branch can still use its own shift. For fixed $j$, the shift $\sigma$ acts on the three components of Fourier mode $\nu$ by $[\sigma\vec x]_\nu=\sigma_\nu[\vec x]_\nu$. The constant choices $\sigma=0$ and $\sigma=\omega_j$ give the two scalar shifts. We approximately solve
\begin{align}
\label{display:corrections:precond-eq}
\Kcal_\Pcal^{-1}\bigl(\Kcal_\gamma(0)-\sigma^2\bigr)\vec t_j
=\Kcal_\Pcal^{-1}\vec r_j.
\end{align}
To use one set of Chebyshev nodes for all branches, we construct the polynomial on the unshifted static operator. For Hermitian positive definite $\eta(0)$, we take the interval endpoints
\begin{align}
\label{display:corrections:interval}
a:=\min\{1,\lambda_{\min}(\eta(0))\},\qquad
b:=\max\{1,\lambda_{\max}(\eta(0))\}.
\end{align}

For $\Kcal_\Pcal\succ0$ we scale the unshifted matrix as
\begin{align}
\label{display:corrections:scaled}
S:=\Kcal_\Pcal^{-1/2}\Kcal_\gamma(0)\Kcal_\Pcal^{-1/2}.
\end{align}
If $aI\preceq\Mcal_\eta(0)\preceq bI$, unitarity of $\Fcal_3$ and~\eqref{display:model:precond} give
\begin{align*}
\vec x^\conjT\Kcal_\gamma(0)\vec x
&=(\Fcal_3\Kcal_\Acal^\conjT\vec x)^\conjT\Mcal_\eta(0)(\Fcal_3\Kcal_\Acal^\conjT\vec x)
+\gamma\vec x^\conjT\Kcal_\Bcal\vec x,\\
\vec x^\conjT\Kcal_\Pcal\vec x
&=\norm{\Kcal_\Acal^\conjT\vec x}_2^2+\gamma\vec x^\conjT\Kcal_\Bcal\vec x.
\end{align*}
Since $a\le1\le b$ in~\eqref{display:corrections:interval} and $\gamma\Kcal_\Bcal\succeq0$, we obtain
\begin{align}
\label{display:corrections:unprecond-cond}
a\Kcal_\Pcal\preceq\Kcal_\gamma(0)\preceq b\Kcal_\Pcal,\qquad
aI_{3N^3}\preceq S\preceq bI_{3N^3},\qquad
\kappa_2(S)\le\frac ba.
\end{align}
The interval in~\eqref{display:corrections:unprecond-cond} depends only on $\eta(0)$ and the background, independently of the grid and geometry. For one-sided interpolation with a nondiagonal tensor, the order bounds on $\Mcal_\eta(0)$ can fail. Section~\ref{subsec:solver:static-bounds} treats this case by bounding the numerical range.

We first consider $\sigma=0$ and $a<b$, and approximate $S^{-1}$ by a polynomial $p_{d-1}(S)$ of degree at most $d-1$. The residual polynomial $\phi_d(t)=1-tp_{d-1}(t)$ satisfies $\phi_d(0)=1$. Under~\eqref{display:corrections:unprecond-cond}, the spectral theorem gives
$$
\norm{I_{3N^3}-Sp_{d-1}(S)}_2
=\max_{\lambda\in\sigma(S)}|\phi_d(\lambda)|
\le\max_{a\le t\le b}|\phi_d(t)|.
$$
The minimizer subject to $\deg\phi_d\le d$ and $\phi_d(0)=1$ is given by~\cite{golub1961chebyshev,saad1985poly}
$$
\phi_d(t)=\frac{T_d((a+b-2t)/(b-a))}{T_d((a+b)/(b-a))},
\qquad p_{d-1}(t)=\frac{1-\phi_d(t)}{t}.
$$
Since $T_d(\cos\theta)=\cos(d\theta)$ and $T_d(\cosh\theta)=\cosh(d\theta)$, the maximum residual is
\begin{align}
\label{display:corrections:epsilon}
\epsilon_d:=\max_{a\le t\le b}|\phi_d(t)|
=\frac{1}{T_d((a+b)/(b-a))}
=\frac{2\rho^d}{1+\rho^{2d}},\qquad
\rho:=\frac{\sqrt b-\sqrt a}{\sqrt b+\sqrt a}.
\end{align}
At the $d+1$ extrema of $\phi_d$ the signs alternate. A smaller maximum would force the real part of the difference to have $d$ zeros in $(a,b)$ and another at zero. Since $1-\epsilon_d\le tp_{d-1}(t)\le1+\epsilon_d$ on $[a,b]$, we obtain
$$
\kappa_2\bigl(p_{d-1}(S)S\bigr)
\le\frac{1+\epsilon_d}{1-\epsilon_d}
=\left(\frac{1+\rho^d}{1-\rho^d}\right)^2
\le\frac ba.
$$
For any fixed choice of the shift in~\eqref{display:corrections:precond-eq}, our expansion direction is
\begin{align}
\label{display:corrections:polynomial-inverse}
\vec t_j^{(d)}
=p_{d-1}\!\left(\Kcal_\Pcal^{-1}\bigl(\Kcal_\gamma(0)-\sigma^2\bigr)\right)\Kcal_\Pcal^{-1}\vec r_j.
\end{align}
At $d=1$, we have $p_0=2/(a+b)$; hence~\eqref{display:corrections:polynomial-inverse} gives direct preconditioning after orthogonalization. The zeros of $T_d$ and the normalization at zero give
\begin{align}
\label{display:corrections:nodes}
\begin{aligned}
\{s_1,\ldots,s_d\}&=\left\{\frac{a+b}{2}+\frac{b-a}{2}\cos\frac{(2i-1)\pi}{2d}:1\le i\le d\right\},\\
\phi_d(t)&=\prod_{\ell=1}^d\left(1-\frac{t}{s_\ell}\right).
\end{aligned}
\end{align}
If $a=b$, then $s_\ell=a$ for all $\ell$ and $\epsilon_d=0$. We use the Leja ordering~\cite{fischer1989richardson,reichel1991richardson} starting with the largest node. Each factor in~\eqref{display:corrections:nodes} gives one Richardson step. For $\ell=1,\ldots,d$, we use
$$
\vec t_j^{(0)}=\vec 0,\qquad \vec w_j^{(0)}=\Kcal_\Pcal^{-1}\vec r_j,\qquad
\Delta\vec t_j=\vec w_j^{(\ell-1)}/s_\ell,\qquad
\vec t_j^{(\ell)}=\vec t_j^{(\ell-1)}+\Delta\vec t_j.
$$
After step $\ell$ of this iteration, the preconditioned residual satisfies
\begin{align*}
\vec w_j^{(\ell)}
&=\Kcal_\Pcal^{-1}\bigl[\vec r_j-(\Kcal_\gamma(0)-\sigma^2)\vec t_j^{(\ell)}\bigr]\\
&=\vec w_j^{(\ell-1)}-\Kcal_\Pcal^{-1}(\Kcal_\gamma(0)-\sigma^2)\Delta\vec t_j.
\end{align*}
Telescoping the above recurrence gives~\eqref{display:corrections:polynomial-inverse} via
$$
t\sum_{\ell=1}^d\frac{1}{s_\ell}\prod_{i=1}^{\ell-1}\left(1-\frac{t}{s_i}\right)
=1-\phi_d(t)=t\,p_{d-1}(t).
$$
Using~\eqref{eq:disc:material-fourier} and~\eqref{display:model:precond}, we write the static operator as
\begin{align}
\label{display:corrections:static-action}
\Kcal_\gamma(0)=\Kcal_\Pcal+
\Kcal_\Acal\widehat{\Mcal}_1\bigl(\Rcal(\eta(0))-I_{3N^3}\bigr)\Kcal_\Acal^\conjT.
\end{align}
Only $\widehat{\Mcal}_1$ in~\eqref{display:corrections:static-action} requires an FFT pair, and the final step $\ell=d$ updates $\vec t_j^{(d)}$ without forming $\vec w_j^{(d)}$. All active branches $j\in\Ical$ share the static operator $\Kcal_\gamma(0)$ and node sequence $(s_1,\ldots,s_d)$, requiring $(d-1)|\Ical|$ FFT pairs and no vector inner products. Algorithm~\ref{alg:cheb-corr} summarizes the resulting matrix-free block Chebyshev field correction.

\begin{algorithm}[!htbp]
\caption{Matrix-free block Chebyshev field correction}
\label{alg:cheb-corr}
\begin{algorithmic}
\Require $[\vec r_j]_{j\in\Ical}$, $\sigma_\nu\in\{0,\omega_j\}$, $\Kcal_\Pcal^{-1}$, $\eta(0)$, $\Mcal_1$, $(s_1,\ldots,s_d)$ from~\eqref{display:corrections:nodes}.
\Ensure $[\vec t_j^{(d)}]_{j\in\Ical}$.
\State $\vec w_j\gets\Kcal_\Pcal^{-1}\vec r_j$, \quad $\vec t_j\gets\vec 0$.
\For{$\ell=1,\ldots,d$}
  \State $\Delta\vec t_j\gets\vec w_j/s_\ell$, \quad $\vec t_j\gets\vec t_j+\Delta\vec t_j$.
  \If{$\ell<d$}
    \State $\vec u_j\gets\bigl(\Rcal(\eta(0))-I_{3N^3}\bigr)\Kcal_\Acal^\conjT\Delta\vec t_j$.
    \State $\vec u_j\gets\Fcal_3^\conjT\bigl(\Mcal_1(\Fcal_3\vec u_j)\bigr)$.
    \State $\vec w_j\gets\vec w_j-\Delta\vec t_j-\Kcal_\Pcal^{-1}\bigl(\Kcal_\Acal\vec u_j-\sigma^2\Delta\vec t_j\bigr)$.
  \EndIf
\EndFor
\State \Return $[\vec t_j]_{j\in\Ical}$.
\end{algorithmic}
\end{algorithm}

For $\sigma=0$, scaling~\eqref{display:corrections:polynomial-inverse} by $\Kcal_\Pcal^{1/2}$ gives the static residual
\begin{align*}
\Kcal_\Pcal^{-1/2}\bigl(\vec r_j-\Kcal_\gamma(0)\vec t_j^{(d)}\bigr)
&=(I_{3N^3}-Sp_{d-1}(S))\Kcal_\Pcal^{-1/2}\vec r_j\\
&=\phi_d(S)\Kcal_\Pcal^{-1/2}\vec r_j.
\end{align*}
For $0<a<b$ and $\vec r_j\ne\vec0$, the spectral theorem under~\eqref{display:corrections:unprecond-cond} and the formula in~\eqref{display:corrections:epsilon} give
\begin{align}
\label{display:corrections:degree-reduction}
\frac{\norm{\Kcal_\Pcal^{-1/2}(\vec r_j-\Kcal_\gamma(0)\vec t_j^{(d)})}_2}
{\norm{\Kcal_\Pcal^{-1/2}\vec r_j}_2}
\le\epsilon_d=\frac{2\rho^d}{1+\rho^{2d}},\qquad
\frac{\epsilon_{d+1}}{\epsilon_d}
=\rho\,\frac{1+\rho^{2d}}{1+\rho^{2d+2}}<1.
\end{align}
Each additional FFT pair per field thus reduces the static bound by a factor approaching $\rho$. To see how this correction acts on a Ritz field, we write $\vec v=\vec x_j-\vec t_j^{(d)}$ and split $\vec r_j$ into $(\Kcal_\gamma(0)-\sigma^2)\vec x_j$ and the remaining terms. Substituting this splitting into~\eqref{display:corrections:polynomial-inverse} gives
\begin{align*}
\vec v
&=\phi_d\!\left(\Kcal_\Pcal^{-1}(\Kcal_\gamma(0)-\sigma^2)\right)\vec x_j\\
&\quad-p_{d-1}\!\left(\Kcal_\Pcal^{-1}(\Kcal_\gamma(0)-\sigma^2)\right)
\Kcal_\Pcal^{-1}\bigl(\Kcal_\gamma(\omega_j)-\Kcal_\gamma(0)+\sigma^2-\omega_j^2 I\bigr)\vec x_j.
\end{align*}
The first term is a Chebyshev filter applied to the Ritz vector~\cite{zhou2007cd,wang2025crs}. When $\eta(\omega_j)=\eta(0)$ and $\sigma=\omega_j$, the second term vanishes. In that case, appending the filtered vector or the correction to a basis containing $\vec x_j$ gives the same space. In a dispersive medium the second term accounts for the change in the material tensor and any omitted shift. Since the correction acts on the full residual, $\vec t_j^{(d)}=\vec 0$ whenever $\vec r_j=\vec 0$.

To assess the correction at $\omega_j$, we evaluate the trial field in the full dispersive problem. Since $\sigma$ is scalar on each Fourier block, it commutes with $\Kcal_\Pcal^{-1/2}$ and we have
$$
\Kcal_\Pcal^{1/2}\bigl[\Kcal_\Pcal^{-1}(\Kcal_\gamma(0)-\sigma^2)\bigr]\Kcal_\Pcal^{-1/2}
=S-\sigma^2\Kcal_\Pcal^{-1}.
$$
Using this similarity in~\eqref{display:corrections:polynomial-inverse}, we obtain
\begin{align}
\label{display:corrections:attainable-residual}
\begin{aligned}
\Kcal_\Pcal^{-1/2}\bigl(\Kcal_\gamma(\omega_j)\vec v-\omega_j^2\vec v\bigr)
&=\phi_d(S-\sigma^2\Kcal_\Pcal^{-1})\Kcal_\Pcal^{-1/2}\vec r_j\\
&\quad-\Kcal_\Pcal^{-1/2}\bigl(\Kcal_\gamma(\omega_j)-\Kcal_\gamma(0)\bigr)\vec t_j^{(d)}\\
&\quad+(\omega_j^2 I-\sigma^2)\Kcal_\Pcal^{-1/2}\vec t_j^{(d)}.
\end{aligned}
\end{align}
The first term in~\eqref{display:corrections:attainable-residual} measures the polynomial error. The second arises from freezing the tensor and the third from omitting the shift on selected modes. Full shifting removes the mass term, and evaluating the operator at $\eta(\omega_j)$ removes the material term. With both choices and the same nodes, the trial residual reduces to
\begin{align}
\label{display:corrections:current-tensor}
\Kcal_\Pcal^{-1/2}\bigl(\Kcal_\gamma(\omega_j)\vec v-\omega_j^2\vec v\bigr)
=\phi_d\!\left(\Kcal_\Pcal^{-1/2}(\Kcal_\gamma(\omega_j)-\omega_j^2 I)\Kcal_\Pcal^{-1/2}\right)
\Kcal_\Pcal^{-1/2}\vec r_j.
\end{align}
The correction in~\eqref{display:corrections:current-tensor} now requires a different material operator for each branch. The static bound~\eqref{display:corrections:degree-reduction} need not hold after shifting or changing the tensor.

\subsection{Block Davidson with Chebyshev correction}
\label{subsec:solver:comparison}

Each direction added to the search space is available to every branch at the next extraction. On a fixed basis we solve~\eqref{display:solver:local-nep} by dense companion linearization or by contour integration~\cite{beyn2012integral} with Newton refinement. We check the pairs in the original local NEP before forming the full residuals in~\eqref{display:solver:block-residual}.

We return the first $\nev$ pairs only when all are available and $\max_{1\le j\le\nev}\norm{\vec r_j}_2\le\mathrm{tol}$. Otherwise we select the active set $\Ical$ from the unconverged retained pairs. If $k+|\Ical|>m_{\max}$, we first perform a thick restart~\cite{paper4,xue2018block}. With $m$ available pairs we update the basis by
\begin{align}
\label{display:solver:restart}
Q_m:=\orth([\vec y_1,\ldots,\vec y_m]),\qquad \Zcal\gets\Zcal Q_m.
\end{align}
Here, $\orth(\cdot)$ returns an orthonormal basis of the column space. With fewer than $m$ pairs, we use the available columns in~\eqref{display:solver:restart}. Since $\Zcal^\conjT\Zcal=I_k$ before the restart, this update preserves the span of the retained fields. We orthogonalize the corrections against the current basis and append the independent directions. After expansion $i$, the enlarged basis satisfies
\begin{align}
\label{display:solver:expansion}
\Zcal^{(i+1)}=[\Zcal,\Tcal],\qquad
(\Zcal^{(i+1)})^\conjT\Zcal^{(i+1)}=I,\qquad
\spn(\Zcal^{(i+1)})=\spn\bigl([\Zcal,[\vec t_j^{(d)}]_{j\in\Ical}]\bigr).
\end{align}
The block $\Tcal$ has at most $|\Ical|$ columns. In particular,~\eqref{display:solver:restart} and~\eqref{display:solver:expansion} ensure that $\vec x_j-\vec t_j^{(d)}\in\spn(\Zcal^{(i+1)})$ for every $j\in\Ical$, even at a thick restart.

The indices $j$ run over the retained pairs in order of increasing $|\omega_j|$, and a higher root cannot replace a missing target. For target-only expansion we restrict $\Ical$ to $j\le\nev$. If a target is missing and $\Ical=\varnothing$, we restart if necessary and append an independent preconditioned field before repeating the extraction. Algorithm~\ref{alg:nonlinear-davidson} summarizes the block iteration.

\begin{algorithm}[!htbp]
\caption{Block nonlinear Davidson with Chebyshev correction}
\label{alg:nonlinear-davidson}
\begin{algorithmic}
\Require $\Zcal_0$, $\nev\le m\le\rank(\Zcal_0)\le m_{\max}$, $m_{\max}\ge2m$, $\mathrm{tol}$, $d$, shift rule and target window.
\Ensure $(\omega_j,\vec x_j)_{j=1}^{\nev}$ with $\max_{1\le j\le\nev}\norm{\vec r_j}_2\le\mathrm{tol}$.
\State $\Zcal\gets\orth(\Zcal_0)$, \quad $(s_1,\ldots,s_d)$ from~\eqref{display:corrections:nodes}.
\Loop
  \State $\Wcal(\omega)\gets\Kcal_\gamma(\omega)\Zcal$, \quad $\Hcal(\omega)\gets\Zcal^\conjT\Wcal(\omega)$ \Comment{new blocks in~\eqref{display:solver:projected-blocks}}
  \State $\Hcal(\omega_j)\vec y_j=\omega_j^2\vec y_j$, \quad $\norm{\vec y_j}_2=1$ \Comment{up to $m$ pairs}
  \State $\vec x_j\gets\Zcal\vec y_j$, \quad $\vec r_j\gets\Wcal(\omega_j)\vec y_j-\omega_j^2\vec x_j$.
  \If{all $\nev$ targets are present and $\max_{1\le j\le\nev}\norm{\vec r_j}_2\le\mathrm{tol}$}
    \State \Return $(\omega_j,\vec x_j)_{j=1}^{\nev}$.
  \EndIf
  \State $\Ical\gets\{j:1\le j\le m,\ j\text{ retained},\ \norm{\vec r_j}_2>\mathrm{tol}\}$.
  \State $[\vec t_j^{(d)}]_{j\in\Ical}\gets$ Algorithm~\ref{alg:cheb-corr} $([\vec r_j]_{j\in\Ical},\sigma,\Kcal_\Pcal^{-1},\eta(0),\Mcal_1,(s_\ell)_{\ell=1}^d)$.
  \If{$\rank(\Zcal)+|\Ical|>m_{\max}$}
    \State $Q_m\gets\orth([\vec y_j]_j)$, \quad $\Zcal\gets\Zcal Q_m$.
    \State $\Hcal(\omega)\gets Q_m^\conjT\Hcal(\omega)Q_m$, \quad $\Wcal(\omega)\gets\Wcal(\omega)Q_m$.
  \EndIf
  \State $\Tcal\gets\orth\bigl((I-\Zcal\Zcal^\conjT)[\vec t_j^{(d)}]_{j\in\Ical}\bigr)$, \quad $\Zcal\gets[\Zcal,\Tcal]$.
\EndLoop
\end{algorithmic}
\end{algorithm}

The cost of updating the local NEP depends on which columns of the search basis change. At a thick restart, we can reuse the projected matrices since substitution of~\eqref{display:solver:restart} into~\eqref{display:solver:local-nep} gives
\begin{align}
\label{display:solver:restart-transfer}
\begin{aligned}
\Kcal_\gamma(\omega)(\Zcal Q_m)&=\Wcal(\omega)Q_m,\\
(\Zcal Q_m)^\conjT\Kcal_\gamma(\omega)(\Zcal Q_m)
&=Q_m^\conjT\Hcal(\omega)Q_m.
\end{aligned}
\end{align}
We apply~\eqref{display:solver:restart-transfer} to each fixed coefficient in~\eqref{eq:solver:separable}. The retained block requires neither material FFTs nor inner products of length $3N^3$. For the expansion in~\eqref{display:solver:expansion}, the new blocks follow from
\begin{align}
\label{display:solver:projected-blocks}
[\Zcal,\Tcal]^\conjT\Kcal_\gamma(\omega)[\Zcal,\Tcal]
=\begin{pmatrix}
\Hcal(\omega)&\Zcal^\conjT\Kcal_\gamma(\omega)\Tcal\\
\Tcal^\conjT\Wcal(\omega)&\Tcal^\conjT\Kcal_\gamma(\omega)\Tcal
\end{pmatrix}.
\end{align}
For real diagonal $P_q$, the definition~\eqref{eq:disc:rmap} gives $\Rcal(P_q)=P_q\otimes I_{N^3}$. Since the mask acts separately on the three components, we have
$$
(\widehat{\Mcal}_1\Rcal(P_q))^\conjT
=\Rcal(P_q)\widehat{\Mcal}_1
=\widehat{\Mcal}_1\Rcal(P_q).
$$
Thus the off-diagonal blocks in~\eqref{display:solver:projected-blocks} are conjugate transposes for each such coefficient and for $\Kcal_\Pcal$. This relation can fail after complex weighting. For $k$ retained and $\ell=\rank(\Tcal)$ new columns, the new block columns require $(r+1)(k+\ell)\ell$ full-length inner products. Hermitian symmetry of the $r$ fixed material terms saves the $rk\ell$ products for the opposite blocks. For rotated hexagonal boron nitride (hBN) we compute both material blocks.

With the new material actions in~\eqref{eq:solver:separable} included, one expansion costs at most
\begin{align}
\label{display:solver:expansion-cost}
(d-1)|\Ical|+r\,\rank(\Tcal)\qquad\text{FFT pairs}.
\end{align}
For diagonal $P_q$, the actions share one application of $\widehat{\Mcal}_1$ per column, and thus the second term in~\eqref{display:solver:expansion-cost} reduces to $\rank(\Tcal)$. If every active field adds one column, the cost per field is then $d$ FFT pairs. For rotated hBN with two separate material actions, it is $d+1$.

\FloatBarrier
\subsection{Operator perturbation and static Chebyshev residual bounds}
\label{subsec:solver:static-bounds}

To estimate the material term in~\eqref{display:corrections:attainable-residual}, we first bound the change in the Maxwell operator by the change in the $3\times3$ tensor. We then estimate the unshifted polynomial error when the target mask in~\eqref{eq:disc:meta-onesided} makes $S$ non-Hermitian. Both estimates use the original circulant transfers in~\eqref{eq:disc:rmap} and exclude the modified interface rows in~\eqref{display:disc:same-side-transfer}.
\begin{lemma}
\label{lem:cheb:tensor-bound}
We assume that $\Kcal_\Pcal\succ0$ and $\norm{\Lambda_{0,i}}_2\le1$ for $i=1,2,3$. For every $C\in\Cbb^{3\times3}$, the linear map $\Rcal$ in~\eqref{eq:disc:rmap} satisfies $\norm{\Rcal(C)}_2\le\norm{C}_2$, and $C\succeq0$ implies $\Rcal(C)\succeq0$. Consequently, for any $\omega,\tilde\omega\in\Omega_{\mathrm{sol}}$, the operator $\Kcal_\gamma$ in~\eqref{display:model:nep} and the scaled static matrix $S$ in~\eqref{display:corrections:scaled} satisfy
\begin{align}
\label{display:corrections:operator-diff}
\norm{\Kcal_\Pcal^{-1/2}\bigl(\Kcal_\gamma(\omega)-\Kcal_\gamma(\tilde\omega)\bigr)\Kcal_\Pcal^{-1/2}}_2
\le\norm{\eta(\omega)-\eta(\tilde\omega)}_2,\qquad
\norm{S-I_{3N^3}}_2\le\norm{\eta(0)-I_3}_2.
\end{align}
In particular, if $0\prec\eta(0)\preceq I_3$, then $\sigma_{\min}(S)\ge a$ for $a$ in~\eqref{display:corrections:interval}.
\end{lemma}
\begin{proof}
At Fourier index $\nu$, we write $z_i=(\Lambda_{0,i})_{\nu\nu}$. With the standard bases of $\Cbb^3$ and $\Cbb^4$, we define
\begin{align*}
\vec v_i&=\overline{z_i}\vec e_1+\sqrt{1-|z_i|^2}\,\vec e_{i+1}\in\Cbb^4,\qquad i=1,2,3,\\
V_\nu&=[\tilde{\vec e}_1\otimes\vec v_1,\tilde{\vec e}_2\otimes\vec v_2,\tilde{\vec e}_3\otimes\vec v_3].
\end{align*}
Since $\norm{\vec v_i}_2=1$ and $\vec v_i^\conjT\vec v_j=z_i\overline{z_j}$ for $i\ne j$, the Fourier block in~\eqref{eq:disc:rmap} satisfies
$$
[\Rcal(C)]_{\nu,\nu}=(C_{ij}\vec v_i^\conjT\vec v_j)_{i,j=1}^3
=V_\nu^\conjT(C\otimes I_4)V_\nu,\qquad V_\nu^\conjT V_\nu=I_3.
$$
Each block thus has norm at most $\norm{C}_2$ and is positive semidefinite when $C\succeq0$.

Since $\Kcal_\Acal\Kcal_\Acal^\conjT\preceq\Kcal_\Pcal$ and $\norm{\widehat{\Mcal}_1}_2\le1$, we have $\norm{\Kcal_\Pcal^{-1/2}\Kcal_\Acal}_2\le1$ and $\norm{\Kcal_\Acal^\conjT\Kcal_\Pcal^{-1/2}}_2\le1$. Applying these bounds to $\Kcal_\gamma(\omega)-\Kcal_\gamma(\tilde\omega)=\Kcal_\Acal\widehat{\Mcal}_1\Rcal(\eta(\omega)-\eta(\tilde\omega))\Kcal_\Acal^\conjT$ and to~\eqref{display:corrections:static-action} proves~\eqref{display:corrections:operator-diff}. When $0\prec\eta(0)\preceq I_3$, we have $a=\lambda_{\min}(\eta(0))$ and $\norm{\eta(0)-I_3}_2=1-a$, which yields $\sigma_{\min}(S)\ge1-\norm{S-I_{3N^3}}_2\ge a$.
\end{proof}

For $a<b$ in~\eqref{display:corrections:interval} and $\max_{1\le i\le3}\eta_{ii}(0)<1$, we next quantify the unshifted residual polynomial norm under one-sided Cross-DoF interpolation via
\begin{align}
\label{display:corrections:material-ellipse}
D:=\diag\bigl(\eta_{ii}(0)\bigr)_{i=1}^3,\qquad
\cosh s:=1+\frac{\norm{\eta(0)-D}_2^2}{2(b-a)(1-\lambda_{\max}(D))},\qquad s\ge0.
\end{align}
The following proposition bounds $\norm{\phi_d(S)}_2$ in terms of the static $3\times3$ tensor parameter $s$.
\begin{proposition}
\label{prop:cheb:unshifted}
We assume that $\Kcal_\Pcal\succ0$, $\eta(0)\succ0$, $a<b$, $D\prec I_3$, and $\norm{\Lambda_{0,i}}_2\le1$ for $i=1,2,3$. With $S$ in~\eqref{display:corrections:scaled}, $\epsilon_d$ and $\rho$ in~\eqref{display:corrections:epsilon}, and $s$ in~\eqref{display:corrections:material-ellipse}, we have
\begin{align}
\label{display:corrections:one-sided}
\norm{\phi_d(S)}_2\le\epsilon_de^{ds}
=\frac{2(\rho e^s)^d}{1+\rho^{2d}},\qquad d\ge1.
\end{align}
\end{proposition}
\begin{proof}
We set $H:=I_{3N^3}-\Rcal(\eta(0))$ and $G:=I_{3N^3}-\Rcal(D)$. Since $\Rcal(I_3)=I_{3N^3}$, Lemma~\ref{lem:cheb:tensor-bound} implies $H\preceq(1-a)I_{3N^3}$, $G\succeq(1-\lambda_{\max}(D))I_{3N^3}\succ0$, and $\norm{H-G}_2\le\norm{\eta(0)-D}_2$. For any unit vector $\vec x\in\Cbb^{3N^3}$, we take $\vec y:=\Kcal_\Acal^\conjT\Kcal_\Pcal^{-1/2}\vec x$, which satisfies $\norm{\vec y}_2\le1$ and $z:=\vec x^\conjT S\vec x=1-\vec y^\conjT\widehat{\Mcal}_1 H\vec y$.

For $|\zeta|=1$, the orthogonal masks give a unitary matrix $U=\widehat{\Mcal}_0+\zeta\widehat{\Mcal}_1$. Since $\Rcal(D)=D\otimes I_{N^3}$ commutes with both masks, $UGU^\conjT=G$. The squared norms of $G^{1/2}U^\conjT\vec y$ and $G^{-1/2}H\vec y$ sum to at least twice the modulus of their inner product. Hence we obtain
\begin{align*}
2|\vec y^\conjT U H\vec y|-2\vec y^\conjT H\vec y
&\le\vec y^\conjT(G+HG^{-1}H-2H)\vec y\\
&=\vec y^\conjT(H-G)G^{-1}(H-G)\vec y\\
&\le\frac{\norm{\eta(0)-D}_2^2}{1-\lambda_{\max}(D)}.
\end{align*}
Since $\vec y^\conjT H\vec y\le1-a$ and $b\ge1$, the sum of the distances to the two foci satisfies
\begin{align}
\label{display:corrections:ellipse-inclusion}
\begin{aligned}
|z-a|+|z-b|
&\le b-1+\max_{|\zeta|=1}|(z-a)+\zeta(1-z)|\\
&=b-1+\max_{|\zeta|=1}|1-a-\vec y^\conjT H\vec y+\vec y^\conjT U H\vec y|\\
&\le b-a+\frac{\norm{\eta(0)-D}_2^2}{2(1-\lambda_{\max}(D))}
=(b-a)\cosh s.
\end{aligned}
\end{align}
By~\eqref{display:corrections:ellipse-inclusion}, the numerical range of $((a+b)I-2S)/(b-a)$ lies in the ellipse with semiaxes $\cosh s$ and $\sinh s$. For $s>0$, the exterior map sends $\xi=(w+w^{-1})/2$ to $e^{-s}w$ for $|w|>e^s$. The polynomial part of $(e^{-s}w)^d$ is $2e^{-ds}T_d(\xi)$ because $2T_d(\xi)=w^d+w^{-d}$. Beckermann's bound for this Faber polynomial~\cite[Theorem~1.1]{beckermann2005faber} yields
\begin{align*}
\norm{\phi_d(S)}_2
&=\epsilon_d\left\|T_d\!\left(\frac{(a+b)I-2S}{b-a}\right)\right\|_2
\le\epsilon_d e^{ds}.
\end{align*}
For $s=0$, the numerical range lies in $[a,b]$ and~\eqref{display:corrections:degree-reduction} applies.
\end{proof}
For diagonal $\eta(0)$, we have $s=0$. The four-point symbol has modulus $|\cos(\theta/2)|(3-\cos^2(\theta/2))/2\le1$. Combining~\eqref{display:corrections:degree-reduction} with Proposition~\ref{prop:cheb:unshifted} gives
$$
\frac{\epsilon_{d+1}e^{(d+1)s}}{\epsilon_de^{ds}}
=\rho e^s\frac{1+\rho^{2d}}{1+\rho^{2d+2}}
\le\frac{2\rho e^s}{1+\rho^2}=\epsilon_1e^s,\qquad
\norm{\phi_d(S)}_2\le(\epsilon_1e^s)^d.
$$
For lossless hBN in~\eqref{display:experiments:hbn-tensors}, $b/a\approx6.726$. Table~\ref{tab:cheb:static-defect} compares~\eqref{display:corrections:degree-reduction} for an aligned optic axis with~\eqref{display:corrections:one-sided} for the cubic body diagonal $\vec c=(1,1,1)^\T/\sqrt3$, for which $e^s\approx1.1293$.

\begin{table}[!htbp]
\centering
\caption{Unshifted correction cost and static residual bounds for lossless hBN, rounded up.}
\label{tab:cheb:static-defect}
\begin{tabular}{@{}lrrrrr@{}}
\toprule
$d$ & 1 & 2 & 3 & 4 & 5\\
\midrule
FFT pairs per active field & 0 & 1 & 2 & 3 & 4\\
Aligned axis, $\epsilon_d$ & 0.742 & 0.379 & 0.174 & 0.078 & 0.035\\
Body diagonal, $\epsilon_de^{ds}$ & 0.837 & 0.483 & 0.250 & 0.126 & 0.063\\
\bottomrule
\end{tabular}
\end{table}
\FloatBarrier

\subsection{Convergence of nonlinear Davidson}
\label{subsec:solver:convergence}

The corrected trial field belongs to the enlarged space, but the next local NEP generally returns a different Ritz field. Near a simple root we compare their residuals. For the lowest Hermitian root we estimate the frequency error directly.

We fix the grid and $d$, assume that $\Kcal_\Pcal\succ0$ and solve the local NEPs exactly. We follow a retained branch $j\in\Ical$ and omit $(i)$ on the current unit Ritz pair. By~\eqref{display:solver:expansion}, the next search space contains both $\vec x_j$ and $\vec t_j^{(d)}$.
\subsubsection{Residual at a simple eigenfrequency}
\label{subsubsec:solver:convergence:simple}

To compare the trial and Ritz residuals, we impose a stability condition on the local extraction. For each $\vec u\in\spn(\Zcal^{(i+1)})$ with $\vec x_j^\conjT\vec u=0$ and each $\xi\in\Cbb$, we assume that some $\vec w\in\spn(\Zcal^{(i+1)})$ satisfies the following bound on the first variation $\vec g$ with a common constant $\beta\in(0,1]$.
\begin{align}
\label{display:solver:extraction-stability}
\begin{aligned}
\vec g&=(\Kcal_\gamma(\omega_j)-\omega_j^2I)\vec u+
\xi(\Kcal_\gamma'(\omega_j)-2\omega_j I)\vec x_j,\\
|\vec w^\conjT\vec g|&\ge\beta\norm{\Kcal_\Pcal^{-1/2}\vec g}_2,
\qquad \norm{\Kcal_\Pcal^{1/2}\vec w}_2=1.
\end{aligned}
\end{align}
The inf--sup condition~\eqref{display:solver:extraction-stability} controls how much of $\vec g$ the projected equations detect. It requires no Hermitian symmetry.
\begin{theorem}
\label{thm:solver:outer-residual}
We assume~\eqref{display:solver:extraction-stability} and suppose that $\eta$ is holomorphic near a simple eigenfrequency $\omega_*$ with unit eigenvector $\vec x_*$. For $(\omega_j,\vec x_j)$ sufficiently close to $(\omega_*,\vec x_*)$, the enlarged local NEP admits a unique nearby eigenpair up to phase. For any modewise shift $\sigma_\nu\in\{0,\omega_j\}$, the scaled residuals $R_i=\norm{\Kcal_\Pcal^{-1/2}\vec r_j^{(i)}}_2$ satisfy
\begin{align}
\label{display:solver:outer-residual}
\beta R_{i+1}\le
\norm{\Kcal_\Pcal^{-1/2}\bigl(\Kcal_\gamma(\omega_j)\vec v-\omega_j^2\vec v\bigr)}_2+O(R_i^2).
\end{align}
If the trial norm in~\eqref{display:solver:outer-residual} is at most $cR_i$ along the retained branch with a common constant $c<\beta$, then the Ritz pairs converge locally at least linearly.
\end{theorem}
\begin{proof}
At a simple root, the adjugate of $\Kcal_\gamma(\omega_*)-\omega_*^2 I$ has rank one. Its columns are multiples of $\vec x_*$ and its rows are multiples of a left null vector. Jacobi's determinant formula implies that this left null vector does not annihilate $(\Kcal_\gamma'(\omega_*)-2\omega_* I)\vec x_*$. Thus at the root, $\vec g=\vec0$ forces $\xi=0$, and $\vec x_*^\conjT\vec u=0$ eliminates the remaining multiple of $\vec x_*$. The full normalized Jacobian is nonsingular. Its inverse remains bounded nearby, so the current error is $O(R_i)$ up to phase.

For the local problem, we impose $\vec x_j^\conjT\vec x=1$. The normalization leaves as many unknowns, including the frequency, as projected equations. The full inverse bound and~\eqref{display:solver:extraction-stability} give
$$
\norm{\vec u}_2+|\xi|
\le C\norm{\Kcal_\Pcal^{-1/2}\vec g}_2
\le\frac C\beta
\max_{\substack{\vec w\in\spn(\Zcal^{(i+1)})\\\norm{\Kcal_\Pcal^{1/2}\vec w}_2=1}}
|\vec w^\conjT\vec g|.
$$
The projected Jacobian therefore has a uniformly bounded inverse. The projected residual is $O(R_i)$ and the second derivatives are uniformly bounded on the fixed grid. The inverse function theorem gives a unique nearby pair with change $O(R_i)$.

For fixed $d$,~\eqref{display:corrections:polynomial-inverse} gives $\vec t_j^{(d)}=O(R_i)$ uniformly over the finitely many shift patterns. We choose the phase of the next unit field so that $\vec x_j^\conjT\vec x_j^{(i+1)}>0$. For the first variation in~\eqref{display:solver:extraction-stability}, we take
$$
\vec u=\frac{\vec v}{\vec x_j^\conjT\vec v}
-\frac{\vec x_j^{(i+1)}}{\vec x_j^\conjT\vec x_j^{(i+1)}},
\qquad \xi=\omega_j-\omega_j^{(i+1)}.
$$
Both denominators are $1+O(R_i)$ and both residuals are $O(R_i)$. Taylor expansion at $(\omega_j,\vec x_j)$ therefore gives
$$
(\Kcal_\gamma(\omega_j)-\omega_j^2 I)\vec v
=\vec r_j^{(i+1)}+\vec g+O(R_i^2).
$$
If $R_{i+1}>0$, Galerkin orthogonality makes $\Kcal_\Pcal^{1/2}\vec w$ and $\Kcal_\Pcal^{-1/2}\vec r_j^{(i+1)}/R_{i+1}$ orthonormal. Bessel's inequality and~\eqref{display:solver:extraction-stability} give
\begin{align*}
\frac{|(\vec r_j^{(i+1)})^\conjT\Kcal_\Pcal^{-1}\vec g|^2}{R_{i+1}^2}
&\le\norm{\Kcal_\Pcal^{-1/2}\vec g}_2^2-|\vec w^\conjT\vec g|^2\\
&\le(1-\beta^2)\norm{\Kcal_\Pcal^{-1/2}\vec g}_2^2.
\end{align*}
Completing the square yields
$$
\norm{\Kcal_\Pcal^{-1/2}(\vec r_j^{(i+1)}+\vec g)}_2^2
\ge\beta^2 R_{i+1}^2+
\left(\norm{\Kcal_\Pcal^{-1/2}\vec g}_2-\sqrt{1-\beta^2}\,R_{i+1}\right)^2.
$$
This proves~\eqref{display:solver:outer-residual}, which also holds for $R_{i+1}=0$. For $c<\beta$, the residuals decay geometrically in a sufficiently small neighborhood. The full inverse bound gives the asserted convergence.
\end{proof}

Theorem~\ref{thm:solver:outer-residual} reduces the convergence question to estimating the trial residual along the retained branch. We now use the three terms in~\eqref{display:corrections:attainable-residual} to separate the effects of the degree, dispersion and shift.
\begin{corollary}
\label{cor:solver:explicit-factor}
Under the hypotheses of Theorem~\ref{thm:solver:outer-residual} and Lemma~\ref{lem:cheb:tensor-bound}, every choice $\sigma_\nu\in\{0,\omega_j\}$ satisfies
\begin{align}
\label{display:solver:factor-shifted}
\begin{aligned}
\beta R_{i+1}
&\le\norm{\phi_d(S-\sigma^2\Kcal_\Pcal^{-1})\Kcal_\Pcal^{-1/2}\vec r_j}_2\\
&\quad+\norm{\eta(\omega_j)-\eta(0)}_2\,\norm{\Kcal_\Pcal^{1/2}\vec t_j^{(d)}}_2\\
&\quad+\norm{(\omega_j^2 I-\sigma^2)\Kcal_\Pcal^{-1/2}\vec t_j^{(d)}}_2+O(R_i^2).
\end{aligned}
\end{align}
If $\sigma=0$, $\eta(0)\preceq I_3$ and the hypotheses of Proposition~\ref{prop:cheb:unshifted} hold, then
\begin{align}
\label{display:solver:factor-unshifted}
\begin{aligned}
\beta R_{i+1}
&\le\left(\epsilon_d e^{ds}
+\frac{1+\epsilon_d e^{ds}}{a}\norm{\eta(\omega_j)-\eta(0)}_2\right)R_i\\
&\quad+|\omega_j|^2\norm{\Kcal_\Pcal^{-1/2}\vec t_j^{(d)}}_2+O(R_i^2).
\end{aligned}
\end{align}
\end{corollary}
\begin{proof}
Applying~\eqref{display:corrections:operator-diff} to the material term in~\eqref{display:corrections:attainable-residual} and using~\eqref{display:solver:outer-residual} give~\eqref{display:solver:factor-shifted}. For $\sigma=0$, Lemma~\ref{lem:cheb:tensor-bound} gives $\sigma_{\min}(S)\ge a$. Since $Sp_{d-1}(S)=I-\phi_d(S)$, we obtain
\begin{align*}
\norm{\Kcal_\Pcal^{1/2}\vec t_j^{(d)}}_2
&=\norm{S^{-1}(I-\phi_d(S))\Kcal_\Pcal^{-1/2}\vec r_j}_2\\
&\le a^{-1}(1+\epsilon_de^{ds})R_i
\end{align*}
by~\eqref{display:corrections:one-sided}. Substitution gives~\eqref{display:solver:factor-unshifted}.
\end{proof}
The direction in~\eqref{display:solver:factor-shifted} matters even for full shifting. At $\omega_*$, the matrix
$$
I-\Kcal_\Pcal^{-1/2}(\Kcal_\gamma(\omega_*)-\omega_*^2 I)\Kcal_\Pcal^{-1/2}
p_{d-1}(S-\omega_*^2\Kcal_\Pcal^{-1})
$$
maps a scaled residual to the corresponding trial residual. The subtracted product is singular, so this matrix has eigenvalue $1$. Its norm on the full space cannot establish contraction.

For rotated lossless hBN in~\eqref{display:experiments:hbn-tensors}, we have $\norm{\eta(\omega)-\eta(0)}_2/a\le0.0806$ for $|f|\le1$, where $f=\omega/(2\pi)$. Evaluating the bounds of Table~\ref{tab:cheb:static-defect} before rounding, we bound the coefficient of $R_i$ in~\eqref{display:solver:factor-unshifted} by $0.985$ at $d=1$ and $0.149$ at $d=5$. The material contribution includes a term independent of $d$. The mass term and the stability constant $\beta$ still enter the convergence criterion.

\subsubsection{Lowest eigenfrequency in the Hermitian case}
\label{subsubsec:solver:convergence:lowest}

For a Hermitian problem, we use the variational characterization of the lowest projected root. This replaces the extraction condition~\eqref{display:solver:extraction-stability} by assumptions on the material and the relative spectral gap.
\begin{theorem}
\label{thm:solver:lowest-root}
We assume~\eqref{display:corrections:unprecond-cond} with $0<a<b$. Near $\omega_*>0$, we assume that $\Kcal_\gamma$ is holomorphic and, for real $\omega$, Hermitian with $\Kcal_\gamma'(\omega)\prec2\omega I$. We suppose that
$$
c\Kcal_\gamma(0)\preceq\Kcal_\gamma(\omega_*)\preceq\Kcal_\gamma(0),\qquad 0<c\le1.
$$
The two lowest eigenvalues of $\Kcal_\gamma(\omega_*)$ satisfy $\lambda_1=\omega_*^2<\lambda_2$, and $\vec x_*$ is a unit eigenvector for $\lambda_1$. For a real Ritz frequency $\omega_j$ and shifts $\sigma_\nu\in\{0,\omega_j\}$, we define
\begin{align}
\label{display:solver:energy-interval}
g:=\begin{cases}
c\bigl(1-\omega_*^2/\lambda_2\bigr),&\sigma=0,\\[2pt]
\dfrac{c}{2-a/b}\bigl(1-\omega_*^2/\lambda_2\bigr),&\sigma\ne0,
\end{cases}
\qquad
\ell:=g(1-\epsilon_d),\qquad u:=1+\epsilon_d.
\end{align}
For sufficiently small $\Delta\omega=\omega_j-\omega_*>0$, the lowest projected root $\omega_j^{(i+1)}$ in $[\omega_*,\omega_j]$ exists and satisfies, for any fixed real $\alpha$,
\begin{align}
\label{display:solver:lowest-rate}
\frac{\omega_j^{(i+1)}-\omega_*}{\Delta\omega}
\le\bigl(q+O(\sqrt{\Delta\omega})\bigr)^2,\qquad
q:=\max_{\ell\le\lambda\le u}|1-\alpha\lambda|.
\end{align}
In particular, $0<\alpha<2/u$ gives $q<1$ and local convergence.
\end{theorem}
\begin{proof}
We set
$$
L=(\Kcal_\gamma(\omega_*)-\omega_*^2 I)^{1/2}\Kcal_\Pcal^{-1/2},
\qquad B=S-\frac{\omega_*^2}{\omega_j^2}\sigma^2\Kcal_\Pcal^{-1}.
$$
Since $0\preceq\sigma^2\preceq\omega_j^2 I$ and $\sigma$ commutes with $\Kcal_\Pcal$, we have $0\preceq L^\conjT L\preceq B\preceq S\preceq bI$. On $[a,b]$, we have $1-\epsilon_d\le t p_{d-1}(t)\le u$. On $[0,a]$, the nodes in~\eqref{display:corrections:nodes} give $0\le\phi_d(t)\le1$ and
$$
p_{d-1}(t)=\sum_{i=1}^d\frac{1}{s_i}\prod_{k=1}^{i-1}(1-t/s_k)
\ge p_{d-1}(a)=\frac{1-\epsilon_d}{a}.
$$
Combining the two intervals, we obtain
\begin{align}
\label{display:solver:positive-polynomial}
p_{d-1}(t)\ge\frac{1-\epsilon_d}{\max\{a,t\}},\qquad
0\le t p_{d-1}(t)\le u,\qquad 0\le t\le b.
\end{align}
For $\sigma=0$, we have $p_{d-1}(S)\succeq(1-\epsilon_d)S^{-1}$. For the other shifts, $\max\{a,t\}\le a+(1-a/b)t$ on $[0,b]$. Applying~\eqref{display:solver:positive-polynomial} to $B$ and using $aI\preceq S$ and $B\preceq S$, we obtain
\begin{align*}
p_{d-1}(B)&\succeq (1-\epsilon_d)\bigl(aI+(1-a/b)B\bigr)^{-1}\\
&\succeq\frac{1-\epsilon_d}{2-a/b}\,S^{-1}.
\end{align*}
The material lower bound gives $\Kcal_\gamma(0)^{-1}\succeq c\Kcal_\gamma(\omega_*)^{-1}$. Hence
\begin{align*}
LS^{-1}L^\conjT
&=(\Kcal_\gamma(\omega_*)-\omega_*^2 I)^{1/2}\Kcal_\gamma(0)^{-1}
(\Kcal_\gamma(\omega_*)-\omega_*^2 I)^{1/2}\\
&\succeq c(I-\omega_*^2\Kcal_\gamma(\omega_*)^{-1}).
\end{align*}
On vectors orthogonal to $\vec x_*$, the last matrix has Rayleigh quotient at least $c(1-\omega_*^2/\lambda_2)$. This gives the lower endpoint $\ell$ in~\eqref{display:solver:energy-interval} for the positive eigenvalues of $Lp_{d-1}(B)L^\conjT$, whose kernel is $\spn\{\vec x_*\}$. These eigenvalues also occur in
$$
p_{d-1}(B)^{1/2}L^\conjT Lp_{d-1}(B)^{1/2}\preceq Bp_{d-1}(B)\preceq uI,
$$
which gives the upper endpoint.

We now take $\vec w=(\Kcal_\gamma(\omega_*)-\omega_*^2 I)^{1/2}\vec x_j\perp\vec x_*$. The spectral gap and $\vec x_j^\conjT\vec r_j=0$ give
\begin{align*}
(\lambda_2-\omega_*^2)(1-|\vec x_*^\conjT\vec x_j|^2)
&\le\norm{\vec w}_2^2\\
&=\omega_j^2-\omega_*^2-\vec x_j^\conjT(\Kcal_\gamma(\omega_j)-\Kcal_\gamma(\omega_*))\vec x_j
=O(\Delta\omega).
\end{align*}
Thus $\vec x_j=\vec x_*+O(\sqrt{\Delta\omega})$ up to phase. Taylor expansion gives
\begin{align}
\label{display:solver:root-energy}
\norm{\vec w}_2^2=(2\omega_*-\vec x_*^\conjT\Kcal_\gamma'(\omega_*)\vec x_*)\Delta\omega+O((\Delta\omega)^{3/2}).
\end{align}
For every shift pattern, $S-\sigma^2\Kcal_\Pcal^{-1}=B+O(\Delta\omega)$ and $\Kcal_\Pcal^{-1/2}\vec r_j=L^\conjT\vec w+O(\Delta\omega)$. By~\eqref{display:corrections:polynomial-inverse}, the trial field $\vec v=\vec x_j-\alpha\vec t_j^{(d)}$ satisfies $\vec v=\vec x_*+O(\sqrt{\Delta\omega})$ and
\begin{align*}
\norm{(\Kcal_\gamma(\omega_*)-\omega_*^2 I)^{1/2}\vec v}_2
&=\norm{(I-\alpha Lp_{d-1}(B)L^\conjT)\vec w}_2+O(\Delta\omega)\\
&\le q\norm{\vec w}_2+O(\Delta\omega).
\end{align*}
The smallest eigenvalue of the projection of $\Kcal_\gamma(\omega)-\omega^2 I$ decreases strictly on $[\omega_*,\omega_j]$. It is nonnegative at $\omega_*$ and nonpositive at $\omega_j$ since the enlarged space contains $\vec x_j$. At its zero $\omega_j^{(i+1)}$, the projected matrix is positive semidefinite. Since $\vec v$ belongs to this space, we obtain
\begin{align*}
0&\le\vec v^\conjT\bigl(\Kcal_\gamma(\omega_j^{(i+1)})-(\omega_j^{(i+1)})^2 I\bigr)\vec v\\
&=\norm{(\Kcal_\gamma(\omega_*)-\omega_*^2 I)^{1/2}\vec v}_2^2\\
&\quad-(2\omega_*-\vec x_*^\conjT\Kcal_\gamma'(\omega_*)\vec x_*)(\omega_j^{(i+1)}-\omega_*)
+O((\Delta\omega)^{3/2}).
\end{align*}
The coefficient of $\Delta\omega$ in~\eqref{display:solver:root-energy} is positive. The preceding two estimates therefore give~\eqref{display:solver:lowest-rate}.
\end{proof}
\noindent Lemma~\ref{lem:cheb:tensor-bound} provides a sufficient condition for the lower material bound. If $\norm{\eta(\omega_*)-\eta(0)}_2<a$, then~\eqref{display:corrections:operator-diff} and~\eqref{display:corrections:unprecond-cond} give
\begin{align*}
\Kcal_\gamma(\omega_*)&\succeq\Kcal_\gamma(0)-\norm{\eta(\omega_*)-\eta(0)}_2\Kcal_\Pcal\\*
&\succeq\left(1-\frac{\norm{\eta(\omega_*)-\eta(0)}_2}{a}\right)\Kcal_\gamma(0).
\end{align*}
The upper material bound remains a separate assumption. Choosing $\alpha=2/(\ell+u)$ minimizes $q$ in~\eqref{display:solver:lowest-rate} and gives
$$
q=\frac{u-\ell}{u+\ell},\qquad
\frac u\ell=\frac1g\frac{1+\epsilon_d}{1-\epsilon_d}
=\frac1g\left(\frac{1+\rho^d}{1-\rho^d}\right)^2.
$$
The factor multiplying $1/g$ equals $b/a$ at $d=1$ and tends to $1$ as $d$ increases. For fixed material and degree, the asymptotic rate is bounded away from $1$ across grids if $c$ and $1-\omega_*^2/\lambda_2$ have uniform positive lower bounds. The local neighborhood may depend on the grid.

\subsubsection{Choice of the shift by Fourier mode for small Bloch wave vectors}
\label{subsubsec:solver:convergence:shift}

The two scalar shifts have complementary effects in~\eqref{display:corrections:attainable-residual}. With $\sigma=0$, the entire mass term remains. With $\sigma=\omega_j$, this term vanishes, but $\omega_j^2\Kcal_\Pcal^{-1}$ can amplify long-wavelength modes. The Fourier representation allows us to locate these modes without additional FFTs.

For Fourier index $\nu$, the block $[\Kcal_\Bcal]_{\nu,\nu}$ in~\eqref{eq:disc:ka-kb} has rank one with trace $\lambda_\nu:=\sum_{i=1}^3|(\Lambda_i)_{\nu\nu}|^2$. Combining~\eqref{eq:disc:fourier-complex} and~\eqref{display:model:precond} gives
\begin{align}
\label{display:corrections:fourier-mass}
\begin{aligned}
[\Kcal_\Pcal]_{\nu,\nu}
&=\lambda_\nu I_3+(\gamma-1)[\Kcal_\Bcal]_{\nu,\nu},\\
\norm{[\Kcal_\Pcal^{-1}]_{\nu,\nu}}_2
&=\frac{1}{\lambda_\nu},\qquad \gamma\ge1.
\end{aligned}
\end{align}
By~\eqref{display:corrections:fourier-mass}, a full shift contributes a block of norm $|\omega_j|^2/\lambda_\nu$ to the scaled operator. We leave the lowest level unshifted and apply the full shift on every higher level for which this ratio is below one. The resulting rule is
\begin{align}
\label{display:corrections:mode-shift}
\sigma_\nu:=
\begin{cases}
\omega_j,&\lambda_\nu>\max\{\lambda_1(\Kcal_\Bcal),|\omega_j|^2\},\\
0,&\text{otherwise}.
\end{cases}
\end{align}
The following proposition contrasts full shifting with~\eqref{display:corrections:mode-shift} as $\wnk\to\vec 0$.
\begin{proposition}
\label{prop:solver:mode-shift}
We assume that $\wnk\ne\vec 0$, $\gamma\ge1$, $d\ge1$ is fixed with positive nodes $(s_1,\ldots,s_d)$ in~\eqref{display:corrections:nodes}, and $\norm{\Lambda_{0,i}}_2\le1$ for $i=1,2,3$.
\begin{enumerate}
\item[(i)] On the simple cubic lattice, $\lambda_1(\Kcal_\Bcal)=\min_\nu\lambda_\nu=\norm{\wnk}_2^2$, and an optical branch with a nonzero limiting frequency satisfies
\begin{align}
\label{display:corrections:gamma-blowup}
\norm{\phi_d(S-\omega_j^2\Kcal_\Pcal^{-1})}_2
\ \sim\ \frac{1}{\prod_{\ell=1}^d s_\ell}
\left(\frac{|\omega_j|^2}{\norm{\wnk}_2^2}\right)^d
\qquad(\wnk\to\vec 0).
\end{align}
\item[(ii)] Among all modewise choices $\tilde\sigma_\nu\in\{0,\omega_j\}$ satisfying $\tilde\sigma_\nu=0$ on the lowest level $\lambda_\nu=\lambda_1(\Kcal_\Bcal)$ and $\norm{\tilde\sigma^2\Kcal_\Pcal^{-1}}_2<1$, the rule~\eqref{display:corrections:mode-shift} minimizes $\norm{(\omega_j^2 I-\tilde\sigma^2)\Kcal_\Pcal^{-1/2}\vec x}_2$ simultaneously for every $\vec x\in\Cbb^{3N^3}$, attaining
\begin{align}
\label{display:corrections:mass-minimum}
\norm{(\omega_j^2 I-\sigma^2)\Kcal_\Pcal^{-1/2}\vec x}_2^2
=|\omega_j|^4\sum_{\lambda_\nu\le\max\{\lambda_1(\Kcal_\Bcal),|\omega_j|^2\}}
\norm{[\Kcal_\Pcal^{-1/2}\vec x]_\nu}_2^2.
\end{align}
For every nonzero $\wnk$, the selected shift satisfies
\begin{align}
\label{display:corrections:mode-bound}
\norm{\sigma^2\Kcal_\Pcal^{-1}}_2
=\max_\nu\frac{|\sigma_\nu|^2}{\lambda_\nu}<1,\qquad
\norm{\phi_d(S-\sigma^2\Kcal_\Pcal^{-1})}_2
\le\prod_{\ell=1}^d\left(1+\frac{2+\norm{\eta(0)-I_3}_2}{s_\ell}\right).
\end{align}
\end{enumerate}
\end{proposition}
\begin{proof}
On the simple cubic lattice, the lowest positive level in Section~\ref{subsec:disc:kc-precond} and~\eqref{display:corrections:fourier-mass} give $\norm{\Kcal_\Pcal^{-1}}_2=\norm{\wnk}_2^{-2}$ for small nonzero $\wnk$. Lemma~\ref{lem:cheb:tensor-bound} gives $\norm{S}_2\le1+\norm{\eta(0)-I_3}_2$. Expanding~\eqref{display:corrections:nodes} in the given order, we obtain
\begin{align*}
\phi_d(S-\omega_j^2\Kcal_\Pcal^{-1})
&=\prod_{\ell=1}^d\left(I-\frac{S}{s_\ell}+\frac{\omega_j^2}{s_\ell}\Kcal_\Pcal^{-1}\right)\\*
&=\frac{(\omega_j^2\Kcal_\Pcal^{-1})^d}{\prod_{\ell=1}^d s_\ell}
+O(\norm{\wnk}_2^{-2(d-1)}).
\end{align*}
Every term in the remainder contains at most $d-1$ factors $\Kcal_\Pcal^{-1}$. Since $\Kcal_\Pcal\succ0$ and $|\omega_j|$ has a positive limit, the reverse triangle inequality gives~\eqref{display:corrections:gamma-blowup}.

By~\eqref{display:corrections:fourier-mass}, an admissible shift must vanish on the lowest level and wherever $\lambda_\nu\le|\omega_j|^2$. For each fixed $\vec x$, orthogonality of the Fourier modes gives
$$
\norm{(\omega_j^2I-\tilde\sigma^2)\Kcal_\Pcal^{-1/2}\vec x}_2^2
=|\omega_j|^4\sum_{\nu:\tilde\sigma_\nu=0}\norm{[\Kcal_\Pcal^{-1/2}\vec x]_\nu}_2^2.
$$
The rule~\eqref{display:corrections:mode-shift} shifts every admissible mode and yields~\eqref{display:corrections:mass-minimum}. Applying the norm bound on $S$ to each factor in~\eqref{display:corrections:nodes} gives~\eqref{display:corrections:mode-bound}.
\end{proof}
The polynomial bound in~\eqref{display:corrections:mode-bound} is uniform as $\wnk\to\vec0$. The minimum in~\eqref{display:corrections:mass-minimum} concerns the mass term for fixed $\vec x$. The correction $\vec t_j^{(d)}$ itself depends on $\sigma$, so minimizing this term need not minimize the trial residual. Both the local NEP and final field verification retain $\omega_j^2$ on every Fourier mode.

\subsection{Choice of the Chebyshev degree}
\label{subsec:solver:degree}

Increasing $d$ by one costs an additional FFT pair per active field, but can reduce the number of fields corrected over the entire iteration. We use this trade-off to predict a degree $d_*$ for FFT work and a degree $d_{\mathrm{time}}$ for runtime.

Each new basis column costs $p$ FFT pairs, with $p=1$ for diagonal $P_q$ and $p=r$ for $r$ separate material actions. We assume that no extra fields are needed to recover missing targets. For $k_0$ initial columns and one final check per requested field, summing~\eqref{display:solver:expansion-cost} gives
\begin{align}
\label{display:solver:total-fft}
\mathrm{FFT\ pairs}(d)
=p k_0+\nev+
\sum_{i=1}^{\mathrm{Iter}-1}
\bigl((d-1)|\Ical_i|+p\,\rank(\Tcal_i)\bigr).
\end{align}
We can reduce $p k_0$ for initial fields supported on single Fourier modes. We write $[\,\cdot\,]_{u,t}$ for the $3\times3$ block from mode $t$ to mode $u$, with indices taken modulo $N$ in each direction. Since $\Mcal_1$ is diagonal, the blocks in~\eqref{eq:disc:mhat} depend only on $u-t$. For the circulant transfers in~\eqref{eq:disc:rmap} and a field supported at $t$, we obtain
\begin{align}
\label{display:solver:mask-translation}
\begin{aligned}
[\widehat{\Mcal}_1]_{u,t}&=[\widehat{\Mcal}_1]_{u-t,0},\\
[\Kcal_\Acal\widehat{\Mcal}_1\Rcal(P_q)\Kcal_\Acal^\conjT\vec x]_u
&=[\Kcal_\Acal]_{u,u}[\widehat{\Mcal}_1]_{u-t,0}
[\Rcal(P_q)\Kcal_\Acal^\conjT]_{t,t}[\vec x]_t.
\end{aligned}
\end{align}
One three-component FFT pair supplies the diagonal matrices $[\widehat{\Mcal}_1]_{u,0}$ for all $u$. Only the mask is translated in~\eqref{display:solver:mask-translation}. With $k_0-3$ single-mode columns and three random fields, the initial cost becomes $1+3p$. When every correction adds a column,~\eqref{display:solver:total-fft} then reduces to
\begin{align}
\label{display:solver:translated-fft}
\mathrm{FFT\ pairs}(d)=1+3p+\nev+(d+p-1)\sum_{i=1}^{\mathrm{Iter}-1}|\Ical_i|.
\end{align}
When every correction adds a column, both counts give the same cost $d+p-1$ per added field. To estimate the number of fields that need correction, we use the dependence of the local rate in Theorem~\ref{thm:solver:lowest-root} on $d$ for the two scalar shifts.

For $0<q<q'<1$,~\eqref{display:solver:lowest-rate} bounds the frequency error ratio by $(q')^2$ sufficiently close to the root. The number of iterations for a fixed reduction is then bounded by a constant times $(1+q')/(1-q')$, since $-\log q'\ge 2(1-q')/(1+q')$. We use $(1+q)/(1-q)$ to model the iteration count. For full shifting we use the minimizing $\alpha$, and for zero shift we use the unscaled trial field in~\eqref{display:corrections:attainable-residual}. Since $1-\ell\ge u-1$,~\eqref{display:solver:energy-interval} gives
\begin{align}
\label{display:solver:degree-factors}
\begin{aligned}
\sigma=\omega_j,\quad \alpha=2/(\ell+u) \quad&\Longrightarrow\quad
g\,\frac{1+q}{1-q}=g\,\frac{u}{\ell}=\frac{1+\epsilon_d}{1-\epsilon_d},\\
\sigma=0,\quad \alpha=1 \quad&\Longrightarrow\quad
g\,\frac{1+q}{1-q}=g\,\frac{2-\ell}{\ell}=\frac{2}{1-\epsilon_d}-g.
\end{aligned}
\end{align}
Both scalings are available for either shift since $\alpha$ does not change the expanded space. We use the two choices in~\eqref{display:solver:degree-factors} to model the two corrections. We take $g\downarrow0$ in the second line, discard factors independent of $d$ and assume comparable mean active block sizes across degrees. We take $s=0$ for the Hermitian interval and replace $\epsilon_d$ by the static bound~\eqref{display:corrections:one-sided} for one-sided interpolation. For $\epsilon_1e^s<1$, we predict the degree $d_*$ by minimizing the corresponding score
\begin{align}
\label{display:solver:degree-work}
\begin{aligned}
\mathrm{work}(d,\omega_j)&=(d+p-1)\frac{1+\epsilon_d e^{ds}}{1-\epsilon_d e^{ds}},\\
\mathrm{work}(d,0)&=(d+p-1)\frac{1}{1-\epsilon_d e^{ds}}.
\end{aligned}
\end{align}
The scores in~\eqref{display:solver:degree-work} are work estimates. In particular, the unshifted polynomial bound need not hold after shifting.

The FFT count alone does not capture the cost of projecting the new columns, orthogonalizing the fields and solving the local NEP. We therefore calibrate the runtime model once per material at a single wave vector for fixed grid and solver settings. At $d=1$ and $d=3$, we use the same initial basis and measure the runtime of the first complete thick-restart cycle. If expansions $i_1$ and $i_2$ trigger the first two restarts, we stop before $i_2$. Denoting by $t_{d,i}$ the runtime between residual checks $i$ and $i+1$, we compute
\begin{align}
\label{display:solver:expansion-time}
\bar t_d=\frac{\sum_{i=i_1}^{i_2-1}t_{d,i}}{\sum_{i=i_1}^{i_2-1}|\Ical_i|}
\quad(d=1,3),\qquad \Delta t=\frac{\bar t_3-\bar t_1}{2}.
\end{align}
For $\Delta t>0$ and matching block widths and restart patterns, we predict $d_{\mathrm{time}}$ by replacing $d+p-1$ in~\eqref{display:solver:degree-work} with $\bar t_1+(d-1)\Delta t$. We reuse~\eqref{display:solver:expansion-time} along the path and for small nonzero Bloch wave vectors. If $\bar t_1>p\Delta t>0$, the ratio $\Delta t+(\bar t_1-p\Delta t)/(d+p-1)$ decreases with $d$. Consequently, the smallest positive integer minimizers satisfy $d_{\mathrm{time}}\ge d_*$.

\Needspace{6\baselineskip}
\section{Numerical Experiments}
\label{sec:experiments}

We test the degree predictions, modewise shift and projection updates on four crystal lattices with eleven dispersive material models. We then examine runtime scaling, compute photonic bands and compare nonlinear Davidson with branch-by-branch QN~+~GD. A separate layered problem tests the accuracy of the Cross-DoF transfers at an interface.

\subsection{Parameter settings}
\label{subsec:experiments:cases}

\subsubsection{Unit cells and wave vectors}
\label{subsubsec:experiments:cases:cells}

\begin{figure}[!htbp]
\centering
\includegraphics[width=0.88\linewidth]{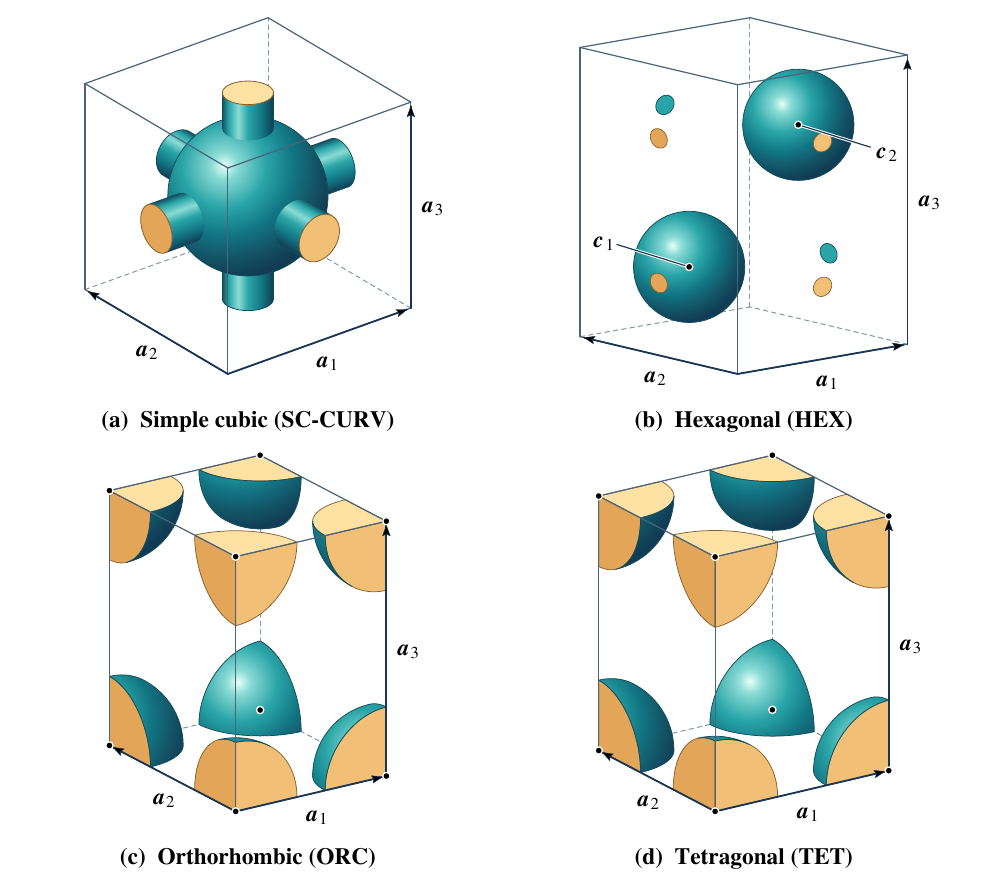}
\caption{The shaded regions form $\Omega_1$ in the four primitive cells. The arrows denote the lattice vectors $\vec a_1,\vec a_2,\vec a_3$.}
\label{fig:experiments:cells}
\end{figure}

Figure~\ref{fig:experiments:cells} shows the four primitive cells used in the band diagrams and the performance comparison.

The simple cubic cell has $\Abf=I_3$. The union of the central sphere and three cylinders in Figure~\ref{fig:experiments:cells}(a) is
\begin{align}
\label{display:cells:simple-cubic}
\Omega_1=\left\{\vec x\in\Omega:
\sum_{i=1}^3(x_i-\tfrac12)^2\le0.345^2
\quad\text{or}\quad
\min_{1\le i<j\le3}\bigl[(x_i-\tfrac12)^2+(x_j-\tfrac12)^2\bigr]\le0.11^2
\right\}.
\end{align}
We use~\eqref{display:cells:simple-cubic} for the isotropic Lorentz dielectric, both hBN models, rotated sapphire, rotated $\alpha$-MoO$_3$ and the nonnormal, strictly accretive and gyrotropic test models.

In the hexagonal cell, $\Abf$ has columns $(1/2,-\sqrt3/2,0)^\T$, $(1/2,\sqrt3/2,0)^\T$ and $(0,0,\sqrt{8/3})^\T$. Two sapphire spheres of radius $0.2936494673$ have fractional centers $(1/3,2/3,1/4)^\T$ and $(2/3,1/3,3/4)^\T$. The orthorhombic and tetragonal cells have $\Abf=\diag(1,1.25,1.50)$ and $\Abf=\diag(1,1,1.30)$, respectively. We center spheres of $\alpha$-MoO$_3$ and rutile TiO$_2$ at the respective lattice points with radii $0.4064445526$ and $0.3597344257$. The spheres occupy $15\%$ of each of these three cells.

\begin{figure}[!htbp]
\centering
\includegraphics[width=\linewidth]{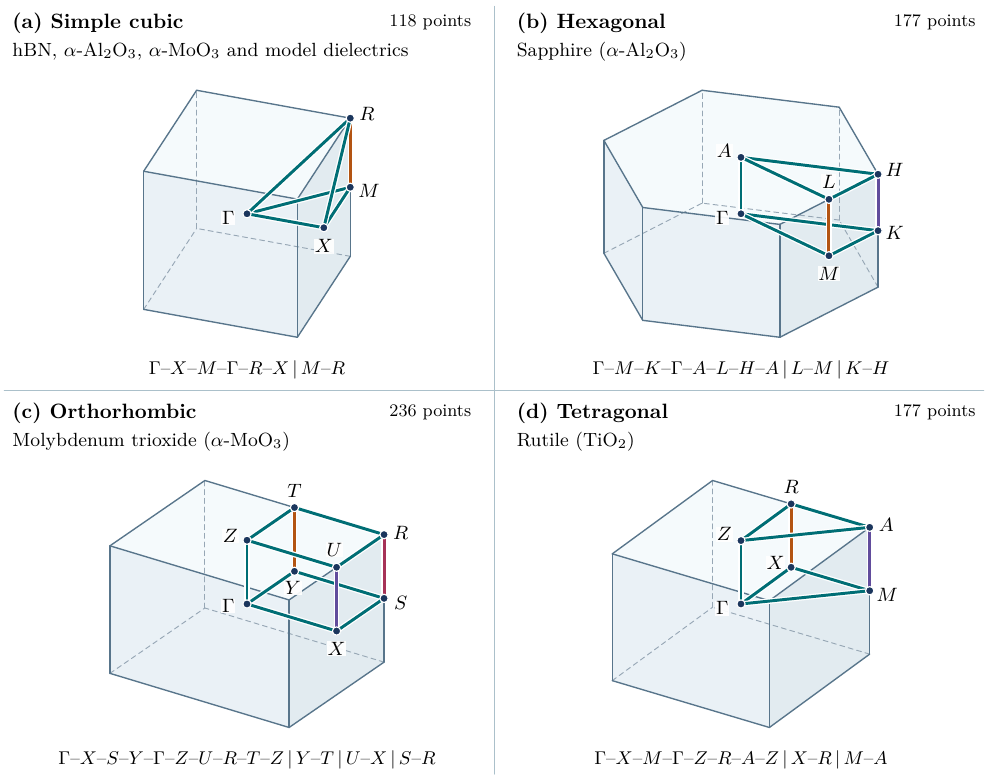}
\caption{Paths in the first Brillouin zones of the cells in Figure~\ref{fig:experiments:cells}. The counts give the numbers of distinct Bloch wave vectors.}
\label{fig:experiments:paths}
\end{figure}

Figure~\ref{fig:experiments:paths} gives the corresponding paths in the first Brillouin zones~\cite{setyawan2010paths}. We use the reciprocal basis $2\pi\Abf^{-\T}$ and divide each segment into 20 equal intervals for the band diagrams. For the performance tests, $j=0,\ldots,4$ gives the five points $(1/2,1/2,j/8)^\T$ on M--R, S--R and M--A for the simple cubic, orthorhombic and tetragonal cells, respectively. We use $(1/2,0,j/8)^\T$ on M--L for the hexagonal cell.

The zone center $\Gamma$ corresponds to $\wnk=\vec 0$. For each lattice, we also test the small nonzero Bloch wave vector
\begin{align}
\label{display:experiments:small-wave-vector}
\wnk=2\pi\Abf^{-\T}(1/40,0,0)^\T.
\end{align}
For the simple cubic cell,~\eqref{display:experiments:small-wave-vector} gives $\wnk=(\pi/20,0,0)^\T$.

\subsubsection{Dielectric functions}
\label{subsec:materials:crystals}

We use $f=\omega/(2\pi)$ and the time dependence $e^{+\imagunit\omega t}$. The background has relative permittivity $I_3$. In $\Omega_1$, the isotropic Lorentz dielectric of~\cite{paper4} has relative permittivity
$$
\varepsilon(\vec x,\omega)=
\left(6+\frac{12}{5.6^2-\omega^2+0.06\imagunit\omega}\right)I_3.
$$
The principal permittivities in~\eqref{display:disc:principal-tensor} follow the factorized model
\begin{align}
\label{display:materials:lossy-tensors}
\varepsilon_q(\omega)=\varepsilon_{\infty,q}
\prod_{\ell}
\frac{f_{\mathrm L,q\ell}^2-f^2+\imagunit g_{\mathrm L,q\ell}f}
     {f_{\mathrm T,q\ell}^2-f^2+\imagunit g_{\mathrm T,q\ell}f}.
\end{align}
Table~\ref{tab:materials:lossy-parameters} gives the dimensionless parameters in~\eqref{display:materials:lossy-tensors} for natural hBN~\cite{giles2018hbn}, $\alpha$-MoO$_3$~\cite{alvarez2020permittivity}, sapphire~\cite{schubert2000sapphire} and rutile~\cite{schoche2013rutile}. For a second sapphire model we halve $f_{\mathrm T,q\ell}$, $f_{\mathrm L,q\ell}$, $g_{\mathrm T,q\ell}$ and $g_{\mathrm L,q\ell}$ and keep $\varepsilon_{\infty,q}$ unchanged.

\begin{table}[!htbp]
\centering
\caption{Oscillator parameters in~\eqref{display:materials:lossy-tensors}. Each group with a common $q$ contributes to one product for the indicated crystal.}
\label{tab:materials:lossy-parameters}
\small
\setlength{\tabcolsep}{2.5pt}
\begin{tabular*}{\linewidth}{@{\extracolsep{\fill}}crrrrr@{\hspace{1.6em}}crrrrr@{}}
\toprule
$q$ & $\varepsilon_{\infty,q}$ & $f_{\mathrm T,q\ell}$ & $f_{\mathrm L,q\ell}$ & $g_{\mathrm T,q\ell}$ & $g_{\mathrm L,q\ell}$ & $q$ & $\varepsilon_{\infty,q}$ & $f_{\mathrm T,q\ell}$ & $f_{\mathrm L,q\ell}$ & $g_{\mathrm T,q\ell}$ & $g_{\mathrm L,q\ell}$\\
\cmidrule(r){1-6}\cmidrule(l){7-12}
\multicolumn{6}{c}{\textit{Natural hBN}} & \multicolumn{6}{c}{\textit{$\alpha$-MoO$_3$}}\\
1 & 4.90 & 3.40000 & 4.03500 & 0.01750 & 0.01750 & \multirow{3}{*}{1} & \multirow{3}{*}{5.78} & 1.01340 & 1.06860 & 0.09820 & 0.09820\\
2 & 2.95 & 1.90000 & 2.06250 & 0.00750 & 0.00750 &  &  & 1.64280 & 1.92600 & 0.01200 & 0.01200\\
\multicolumn{6}{c}{} &  &  & 1.99740 & 1.99840 & 0.00070 & 0.00070\\
\cmidrule(r){1-6}\cmidrule(l){7-12}
\multicolumn{6}{c}{\textit{Rutile TiO$_2$}} & 2 & 6.07 & 1.08920 & 1.70020 & 0.01900 & 0.01900\\
\multirow{5}{*}{1} & \multirow{5}{*}{5.96} & 0.47150 & 0.91425 & 0.03675 & 0.02200 & 3 & 4.47 & 1.91340 & 2.01380 & 0.00300 & 0.00300\\
\cmidrule(l){7-12}
 &  & 0.94825 & 1.11225 & 0.04825 & 0.04600 & \multicolumn{6}{c}{\textit{Sapphire}}\\
 &  & 1.25125 & 2.07400 & 0.05600 & 0.10975 & \multirow{4}{*}{1} & \multirow{4}{*}{3.077} & 1.92495 & 1.93800 & 0.01650 & 0.01550\\
 &  & 1.39000 & 1.37250 & 0.16175 & 0.14450 &  &  & 2.19550 & 2.40840 & 0.01550 & 0.00950\\
 &  & 1.95250 & 1.95000 & 0.19275 & 0.17600 &  &  & 2.84500 & 3.14750 & 0.02350 & 0.02950\\
\cmidrule(r){1-6}
\multirow{3}{*}{2} & \multirow{3}{*}{7.16} & 0.43075 & 1.99125 & 0.05000 & 0.11600 &  &  & 3.16815 & 4.53300 & 0.02500 & 0.07350\\
\cmidrule(l){7-12}
 &  & 1.46750 & 1.46000 & 0.14050 & 0.13000 & \multirow{2}{*}{2} & \multirow{2}{*}{3.072} & 1.98760 & 2.55435 & 0.02650 & 0.00550\\
 &  & 1.77500 & 1.77250 & 0.17175 & 0.18725 &  &  & 2.91205 & 4.40550 & 0.01500 & 0.07700\\
\bottomrule
\end{tabular*}
\end{table}

For the optic axis in~\eqref{display:disc:uniaxial}, we take the third coordinate axis for aligned sapphire and rutile, and $\vec c=(1,1,1)^\T/\sqrt3$ for hBN and rotated sapphire. For lossless hBN, we set the damping coefficients of~\cite[Table~1]{yin2016phonon} to zero and obtain
\begin{align}
\label{display:experiments:hbn-tensors}
\varepsilon(\vec x,\omega)=4.87\,\frac{4.025^2-f^2}{3.425^2-f^2}P_1
 +2.95\,\frac{2.075^2-f^2}{1.950^2-f^2}P_2.
\end{align}
For $\alpha$-MoO$_3$, the entries $q=1,2,3$ in Table~\ref{tab:materials:lossy-parameters} correspond to the crystallographic axes $a$, $c$ and $b$, respectively. In the aligned case, the projectors $P_1,P_2,P_3$ act along the first, second and third coordinate axes, respectively. In the rotated case, the corresponding unit vectors are $(1,-1,0)^\T/\sqrt2$, $(1,1,-2)^\T/\sqrt6$ and $\vec c$.

For the remaining three tests, we prescribe the dielectric tensors directly to examine specific matrix properties. The nonnormal dielectric uses two nonorthogonal directions $\vec c$ and $\vec v=(1,2,-1)^\T/\sqrt6$. Its relative permittivity is
\begin{align}
\label{display:materials:nonnormal}
\varepsilon(\vec x,\omega)=\left(
\tfrac12 I_3-\frac{0.6\,\vec c\vec c^\T}{4-f^2+0.04\imagunit f}
-\frac{0.9\,\vec v\vec v^\T}{9-f^2+0.04\imagunit f}
\right)^{-1}.
\end{align}
Since $\vec c^\T\vec v=\sqrt2/3$, the two rank-one projectors in~\eqref{display:materials:nonnormal} do not commute. For real $f>0$, the ratio of their coefficients is nonreal; hence, $\eta(\omega)\eta(\omega)^\conjT\ne\eta(\omega)^\conjT\eta(\omega)$.

For the strictly accretive model, we take $Q_{pq}=\exp(2\pi\imagunit pq/3)/\sqrt3$ for $p,q=0,1,2$, with $(r_0,r_1,r_2)=(1,2,3)$, $(h_0,h_1,h_2)=(0.035,0.075,0.12)$ and $(\ell_0,\ell_1,\ell_2)=(0.025,0.05,0.08)$. The relative permittivity is
\begin{align}
\label{display:materials:accretive}
\varepsilon(\vec x,\omega)=Q\diag\left(
\frac{r_q-\imagunit\omega}{h_qr_q-\imagunit\ell_q\omega}
\right)_{q=0}^2 Q^\conjT.
\end{align}
For real $\omega$, unitarity of $Q$ and~\eqref{display:materials:accretive} give strict accretivity of $\eta(\omega)$ since
\begin{align*}
\re\frac{h_qr_q-\imagunit\ell_q\omega}{r_q-\imagunit\omega}
&=\frac{h_qr_q^2+\ell_q\omega^2}{r_q^2+\omega^2}>0.
\end{align*}

For the gyrotropic dielectric, we take $\vec u_{\pm1}=(1,\pm\imagunit,0)^\T/\sqrt2$ and $\vec u_0=(0,0,1)^\T$. The two circular polarizations and the axial direction give
\begin{align}
\label{display:materials:gyrotropic}
\varepsilon(\vec x,\omega)=4.5\sum_{s=-1}^1
\left(1+\frac{1.8^2}{1.2^2-f^2-0.35sf+0.02\imagunit f}\right)\vec u_s\vec u_s^\conjT.
\end{align}
The opposite shifts for $s=\pm1$ in~\eqref{display:materials:gyrotropic} give $\varepsilon_{12}=-\varepsilon_{21}\ne0$ for real $f>0$.

\subsubsection{Solver settings}
\label{subsubsec:experiments:cases:solvers}

Each three-dimensional solve uses one BW1000 DCU in complex double precision. The one-dimensional layered tests use a CPU. Runtime covers one cold start from process launch through final field verification and process exit. Segment entries are five-point arithmetic means. Peak denotes the maximum sampled board memory.

We initialize nonlinear Davidson (ND) with the lowest transverse Fourier modes and three orthogonalized random transverse fields. Within each comparison of field corrections we fix the initial basis and local NEP solver and retain $m=13$ pairs at thick restart. For the degree tests and band diagrams, we solve~\eqref{display:solver:local-nep} by contour integration~\cite{beyn2012integral} with Newton refinement for $\alpha$-MoO$_3$, sapphire and rutile, and by dense companion linearization otherwise.

Candidate roots must satisfy $\re f>0$, $-0.05\le\Imag f\le0.25$, and $10^{-8}\le|f|\le f_{\max}$, where $f_{\max}=0.88$ for Lorentz, $0.95$ for $\alpha$-MoO$_3$, $0.42$ for rutile, $1.45$ and $0.90$ for the tabulated and halved sapphire models, respectively, $1.25$ for the nonnormal band calculation and M reference, and $1.00$ otherwise. Accepted independent fields must have longitudinal norm at most $10^{-8}$, with the absolute physical, absolute compensated, and relative physical residuals each at most $10^{-5}$.

The degree comparisons and band calculations use $N=150$, $m_{\max}=32$, and fourth-order differences, except that Lorentz uses tenth-order differences and tabulated sapphire uses $m_{\max}=48$. The iteration limits are $300$ for the three ten-target degree comparisons, $120$ for tabulated sapphire, and $500$ for the remaining band paths. In the ten-target comparisons, the divergence penalty is $\gamma=4\pi^2$ on the segments, while~\eqref{eq:disc:gamma} gives $\gamma=1200$ on the hexagonal cell and $\gamma=1600$ on the remaining cells at the small wave vector~\eqref{display:experiments:small-wave-vector}.

\FloatBarrier

\subsection{Choice of the Chebyshev degree and comparison of field corrections}
\label{subsec:experiments:chebyshev-degree}

We first test whether fewer outer iterations offset the extra FFTs in Algorithm~\ref{alg:cheb-corr}. We compare ND at $d_*$ and $d_{\mathrm{time}}$ with direct preconditioning $\Kcal_\Pcal^{-1}$ ($d=1$ after orthogonalization) and NJD. For ND we take $\sigma=\omega_j$ on the segments and at M, and $\sigma=0$ at the small wave vector~\eqref{display:experiments:small-wave-vector}. NJD replaces the Chebyshev step in Algorithm~\ref{alg:nonlinear-davidson} by a GMRES correction under the same outer restart and stopping rules. GMRES uses left preconditioner $\Kcal_\Pcal^{-1}$, relative tolerance $0.05$, restart length $10$ and at most $15$ steps per active field.

For Lorentz, rotated lossless hBN, aligned $\alpha$-MoO$_3$ and aligned sapphire, the parameters $(b/a,e^s,p)$ in~\eqref{display:solver:degree-work} are $(6.383,1,1)$, $(6.726,1.1293,2)$, $(14.790,1,1)$ and $(11.612,1,1)$, respectively. We compute $a,b$ and $s$ from~\eqref{display:corrections:interval} and~\eqref{display:corrections:material-ellipse}.

We calibrate~\eqref{display:solver:expansion-time} over one restart cycle at each of $d=1$ and $d=3$, at S for $\alpha$-MoO$_3$ and at M otherwise. Including preliminary steps, these $18$ expansions give the same seven predictions as a longer calibration with $403$ expansions at $d=1$ and four at $d=3$. Table~\ref{tab:experiments:campaign-scal} reports the FFT counts and runtimes.

\begin{table}[!htbp]
\centering
\caption{Field corrections at $N=150$. All targets passed the field checks. Best gives the fastest tested ND degree among $1,2,3,4,5,7$, excluding $2$ on S--R and including $6$ for sapphire and for $\alpha$-MoO$_3$ at small $\wnk$. The last two columns give iterations and peak memory (GiB) at $d_{\mathrm{time}}$.}
\label{tab:experiments:campaign-scal}
\small
\setlength{\tabcolsep}{1.9pt}
\begin{tabular*}{\linewidth}{@{\extracolsep{\fill}}ll*{13}{r}@{}}
\toprule
& & \multicolumn{3}{c}{Degree} & \multicolumn{4}{c}{FFT pairs} & \multicolumn{4}{c}{runtime (s)} & \multicolumn{2}{c}{$d_{\mathrm{time}}$}\\
\cmidrule(lr){3-5}\cmidrule(lr){6-9}\cmidrule(lr){10-13}\cmidrule(lr){14-15}
Material & Set & $d_*$ & $d_{\mathrm{time}}$ & Best & $d=1$ & NJD & $d_*$ & $d_{\mathrm{time}}$ & $d=1$ & NJD & $d_*$ & $d_{\mathrm{time}}$ & Iter & Peak\\
\midrule
Lorentz & \multirow{2}{*}{M--R} & 3 & 4 & 5 & 632.4 & 1,016.8 & 460.8 & 491.4 & 51.29 & 32.33 & 23.34 & 21.65 & 21.4 & 15.11\\
Lossless hBN & & 4 & 5 & 5 & 1,194.8 & 1,082.8 & 574.4 & 603.2 & 59.96 & 33.40 & 22.74 & 22.40 & 16.2 & 20.09\\
$\alpha$-MoO$_3$ & S--R & 4 & 7 & 7 & 1,352.6 & 1,957.2 & 765.8 & 885.6 & 140.33 & 55.66 & 33.88 & 30.08 & 26.6 & 25.07\\
\midrule
Lorentz & \multirow{3}{*}{Small $\wnk$} & 2 & 4 & 4 & 585 & 1,033 & 515 & 595 & 49.45 & 35.42 & 29.63 & 23.76 & 26 & 13.15\\
Lossless hBN & & 3 & 5 & 4 & 1,140 & 1,203 & 696 & 866 & 60.20 & 39.54 & 28.30 & 28.08 & 26 & 18.13\\
$\alpha$-MoO$_3$ & & 3 & 6 & 6 & 1,036 & 1,364 & 675 & 807 & 104.67 & 45.49 & 34.39 & 27.91 & 20 & 25.07\\
\midrule
Sapphire & M & 4 & 6 & 6 & 597 & --- & 564 & 646 & 55.78 & --- & 25.12 & 23.52 & 16 & 30.51\\
\bottomrule
\end{tabular*}
\end{table}

The ten-target tests use reflected edge sampling and reversed half-step transfers for nondiagonal tensors. All ten frequencies matched the reference values within $10^{-6}$ in $f$, including multiplicities. The sapphire test at M uses the band discretization. All eleven targets passed the field checks at each degree, with the $d=5$ run as the frequency reference. The ten-target ND runs used different BW1000 DCUs for odd and even degrees, so small differences in runtime can include variation between devices.
\begin{enumerate}
\item[(i)] Relative to direct preconditioning, ND at $d_{\mathrm{time}}$ reduced the iteration counts from $68$--$197.4$ to $16$--$26.6$ and gave speedups of $2.08$--$4.67$. For Lorentz at small $\wnk$ and sapphire at M, runtime decreased even though the FFT counts increased.
\item[(ii)] Relative to NJD, ND at $d_{\mathrm{time}}$ used $28\%$--$55\%$ fewer FFT pairs and reduced runtime by $29\%$--$46\%$ in the six ten-target tests. For hBN on M--R, NJD needed fewer iterations on average ($11.6$ versus $16.2$) but more FFT pairs ($1{,}082.8$ versus $603.2$).
\item[(iii)] The FFT model selected the minimum in all six ten-target rows, saving $12\%$--$52\%$ over $d=1$. On the three segments, $d_*$ minimized the five-point means and attained the individual minima at $11$ of the $15$ points. For sapphire, $d_*=4$ required $564$ FFT pairs, compared with $526$ at $d=2$. The runtime model attained five of the seven minima. The exceptions were Lorentz on M--R ($21.65$~s versus $21.61$~s at $d=5$) and hBN at small $\wnk$ ($28.08$~s versus $27.81$~s at $d=4$).
\end{enumerate}

For rutile at $N=150$, the degree also affected whether the fields met the tolerances within the iteration limit. Direct preconditioning reached $500$ iterations at each of the six points without a single accepted target. At $d=11$, all ten targets passed at each point. The mean runtime on M--A fell from $393.48$ to $48.45$~s ($39.4$ iterations), and the runtime at small $\wnk$ fell from $392.89$ to $41.34$~s ($28$ iterations).
\FloatBarrier

\subsection{Effect of the modewise shift and projection updates}
\label{subsec:experiments:mode-shift}

For the small wave vector in Table~\ref{tab:experiments:campaign-scal}, ND used $\sigma=0$ on every mode. We now keep $d$ fixed and restore the shift on selected modes according to Proposition~\ref{prop:solver:mode-shift}. Table~\ref{tab:experiments:mode-shift} shows the effect of this change followed by the projection and residual updates.

Within each group we fix the initial basis, local solver and tolerances on a single BW1000 DCU, with one cold start per configuration and wave vector. We restrict $\Ical_i$ to unconverged targets ($j\le10$) and use $m=13$, with $m_{\max}=32$ at $N=150$ and $48$ at $N=120$. Every run recovered all ten targets within $4.53\times10^{-11}$ in $f$ of an eleven-root reference solve at tolerance $2\times10^{-6}$. We independently verified the field residuals and cluster ranks.

\begin{table}[!htbp]
\centering
\caption{Cumulative ablation of the modewise shift and projection updates on one BW1000 DCU. Each group begins with its own baseline. The final two rows report five-point means on S--R; all other rows use the small wave vector~\eqref{display:experiments:small-wave-vector}. Every run recovered all ten targets.}
\label{tab:experiments:mode-shift}
\small
\setlength{\tabcolsep}{3pt}
\begin{tabular*}{\linewidth}{@{\extracolsep{\fill}}llrrrrr@{}}
\toprule
Material, $N$, $d$ & Change & Iter & $\sum_i|\Ical_i|$ & FFT pairs & runtime (s) & Peak (GiB)\\
\midrule
Lorentz, $150$, $4$ & $\sigma=0$ & 26 & 142 & 595 & 23.81 & 15.11\\
\cline{3-5}\cline{7-7}
 & Modewise shift & \multirow{2}{*}{20} & \multirow{2}{*}{113} & \multirow{2}{*}{479} & 20.90 & \multirow{2}{*}{13.15}\\
 & Updates &  &  &  & 19.30 & \\
\midrule
hBN, $150$, $5$ & $\sigma=0$ & 26 & 137 & 866 & 27.66 & \multirow{3}{*}{20.09}\\
\cline{3-5}
 & Modewise shift & \multirow{2}{*}{16} & \multirow{2}{*}{88} & 572 & 21.61 & \\
 & Updates, translation &  &  & 545 & 19.70 & \\
\midrule
$\alpha$-MoO$_3$, $150$, $6$ & $\sigma=0$ & 20 & 130 & 807 & 28.06 & 25.07\\
\cline{3-5}
 & Modewise shift & \multirow{5}{*}{16} & \multirow{5}{*}{107} & \multirow{4}{*}{669} & 25.01 & 23.11\\
\cline{7-7}
 & Restart congruence &  &  &  & 23.60 & \multirow{4}{*}{25.07}\\
 & Hermitian coefficients &  &  &  & 22.85 & \\
 & Block residuals &  &  &  & 21.77 & \\
\cline{5-5}
 & Mask translation &  &  & 656 & 21.36 & \\
\midrule
$\alpha$-MoO$_3$, $120$, $5$ & $\sigma=0$ & 18 & 125 & 652 & 19.15 & 17.95\\
 & $\sigma_\nu$, updates, translation & 16 & 111 & 569 & 15.85 & 16.94\\
\midrule
$\alpha$-MoO$_3$, $150$, $7$ & $\sigma=\omega_j$, $\eta(0)$ & 26.6 & 122.6 & 885.6 & 29.69 & \multirow{2}{*}{25.07}\\
 & $\eta(\omega_j)$, updates, translation & 26.4 & 118.2 & 841.4 & 24.42 & \\
\bottomrule
\end{tabular*}
\end{table}

At the small wave vector~\eqref{display:experiments:small-wave-vector} with $N=150$, the maximum ratios $|\omega_j|^2/\lambda_\nu$ over the ten target roots on the lowest and second distinct Fourier levels are
$$
(780.00,\,0.513)\quad\text{for Lorentz},\quad
(964.42,\,0.634)\quad\text{for hBN},\quad
(451.30,\,0.634)\quad\text{for }\alpha\text{-MoO}_3.
$$
For all three materials, the maximum ratio exceeds $450$ on the lowest level and is less than $1$ on the second. Hence~\eqref{display:corrections:mode-shift} omits the shift on the lowest level alone at the converged frequencies. With $\eta(0)$ fixed, this change reduces the iteration count from $26$ to $20$ for Lorentz, from $26$ to $16$ for hBN and from $20$ to $16$ for $\alpha$-MoO$_3$. For hBN, the number of corrected fields drops from $137$ to $88$. By~\eqref{display:solver:total-fft}, the saving is $(5+2-1)(137-88)=294$ FFT pairs, or $33.9\%$.

The updates in Table~\ref{tab:experiments:mode-shift} comprise the congruence~\eqref{display:solver:restart-transfer}, the conjugate transposes in~\eqref{display:solver:projected-blocks} where applicable, and the block residuals~\eqref{display:solver:block-residual}. For aligned $\alpha$-MoO$_3$ with $N=150$ at the small wave vector, the first two updates reduced the projection inner products from $22{,}987$ to $16{,}721$ and then to $11{,}588$.

With $k_0=17$, translation in~\eqref{display:solver:translated-fft} saved $17p-(1+3p)$ FFT pairs, namely $13$ for $\alpha$-MoO$_3$ and $27$ for hBN. We used direct evaluation of the initial columns for Lorentz because translation changed the initial maximum physical residual by $1.60\times10^{-6}$ in relative terms.

On S--R both methods use $\sigma=\omega_j$. We combine~\eqref{display:corrections:current-tensor} with the projection and residual updates and mask translation. The mean saving of $44.2$ FFT pairs consists of $7(122.6-118.2)=30.8$ pairs from fewer corrections and $13.4$ from initialization. The mean cost of projection and residual evaluation fell from $9.65$ to $5.02$ s. Runtime decreased by $17.8\%$ on average and fell at all five points, although the iteration count increased at three.
\FloatBarrier

\subsection{Runtime scaling with magnetic-field DoFs}
\label{subsec:experiments:runtime-dofs}

We compare five grids with $N=100,120,150,180,200$, an eightfold increase in DoFs. For each material and location, we select the fixed method and degree with the smallest total runtime among those recovering all targets on every grid. We use five-point means on segments. Each run uses one BW1000 DCU, with different devices across the series.

The ten-target tests use $m_{\max}=48,48,32,32,28$ and the sampling in Section~\ref{subsec:experiments:chebyshev-degree}. At small $\wnk$ we halve the oscillator frequencies and damping constants for both sapphire arrays and omit the mixed-derivative transfer in the hexagonal cell. At M the hexagonal array uses eleven targets, the band discretization, tabulated parameters and $m_{\max}=48,48,48,32,28$. Reference solves use one additional root and tolerance $2\times10^{-6}$. We match targets one to one within $10^{-6}$ in $f$, including multiplicities.

We fit runtime in seconds against millions of DoFs by least squares, with
\begin{align}
\label{display:experiments:runtime-dofs}
(\alpha,\beta)=\operatorname*{arg\,min}_{A,B\in\Rbb}
\sum_{N\in\{100,120,150,180,200\}}
\left(\mathrm{runtime}(N)-A-B\,\frac{3N^3}{10^6}\right)^2.
\end{align}
At small $\wnk$, the modewise shift with the updates in Table~\ref{tab:experiments:mode-shift} gave the shortest accepted runtime among the tested configurations for all eleven models on every grid. The S--R series in Table~\ref{tab:experiments:runtime-dofs} uses $\eta(\omega_j)$ as in~\eqref{display:corrections:current-tensor}.

\begin{table}[!htbp]
\centering
\caption{End-to-end ND runtime scaling across five grids ($3.0\times10^6$ to $2.4\times10^7$ magnetic-field DoFs) with zero missed targets. Iter gives the iteration range across the five grids, and Peak gives the maximum sampled board memory in GiB.}
\label{tab:experiments:runtime-dofs}
\small
\setlength{\tabcolsep}{2pt}
\begin{tabular*}{\linewidth}{@{\extracolsep{\fill}}lrrrrrrrrrrr@{}}
\toprule
& & \multicolumn{5}{c}{runtime (s) at grid size $N$} & \multicolumn{3}{c}{Least squares fit} & & \\
\cmidrule(lr){3-7}\cmidrule(lr){8-10}
Material & $d$ & $100$ & $120$ & $150$ & $180$ & $200$ & $\alpha$ & $\beta$ & $R^2$ & Iter & Peak\\
\midrule
\multicolumn{12}{@{}l}{\textit{Small $\wnk$, ten targets, modewise shift $\sigma_\nu$}}\\
Lorentz & 4 & 13.04 & 14.69 & 19.30 & 26.31 & 39.62 & 8.06 & 1.215 & 0.962 & 19--23 & 32.53\\
Lossless hBN & 5 & 13.19 & 14.69 & 19.70 & 26.11 & 39.22 & 8.36 & 1.189 & 0.962 & 15--16 & 42.90\\
Aligned $\alpha$-MoO$_3$ & 6 & 13.84 & 15.55 & 21.36 & 29.81 & 45.60 & 7.78 & 1.459 & 0.964 & 15--17 & 53.27\\
Natural hBN & 5 & 13.79 & 15.34 & 19.85 & 26.46 & 39.39 & 8.99 & 1.169 & 0.961 & 15--16 & 42.90\\
Rotated $\alpha$-MoO$_3$ & 5 & 15.60 & 17.95 & 25.71 & 36.72 & 58.76 & 7.35 & 1.973 & 0.959 & 19--22 & 53.27\\
Rotated sapphire & 5 & 14.50 & 16.55 & 23.05 & 32.07 & 51.94 & 7.30 & 1.699 & 0.950 & 16--20 & 42.90\\
Hexagonal sapphire & 5 & 13.99 & 15.65 & 21.56 & 29.66 & 46.94 & 7.60 & 1.502 & 0.953 & 18--21 & 42.90\\
Rutile & 11 & 18.75 & 21.26 & 34.92 & 50.95 & 91.48 & 4.00 & 3.300 & 0.939 & 22--26 & 42.90\\
Nonnormal & 5 & 13.44 & 14.90 & 18.90 & 24.86 & 38.93 & 8.48 & 1.147 & 0.939 & 10--13 & 53.27\\
Strictly accretive & 7 & 18.19 & 21.05 & 32.12 & 46.85 & 82.49 & 5.35 & 2.909 & 0.939 & 27--33 & 53.27\\
Gyrotropic & 5 & 17.74 & 20.10 & 26.96 & 38.68 & 64.02 & 8.41 & 2.098 & 0.940 & 19--23 & 53.27\\
\midrule
\multicolumn{12}{@{}l}{\textit{M, eleven targets, $\sigma=\omega_j$ with the tabulated sapphire parameters}}\\
Hexagonal sapphire & 6 & 14.04 & 15.84 & 23.52 & 34.87 & 54.70 & 6.05 & 1.885 & 0.967 & 16--22 & 55.06\\
\midrule
\multicolumn{12}{@{}l}{\textit{Five-point means, ten targets per wave vector, $\sigma=\omega_j$}}\\
Lorentz, M--R & 5 & 13.75 & 15.46 & 21.61 & 28.90 & 43.17 & 8.43 & 1.350 & 0.970 & 16.8--21.6 & 32.53\\
Lossless hBN, M--R & 5 & 14.10 & 15.92 & 22.40 & 30.53 & 45.67 & 8.35 & 1.453 & 0.971 & 13.8--16.8 & 42.90\\
Aligned $\alpha$-MoO$_3$, S--R & 7 & 14.30 & 16.20 & 24.42 & 34.73 & 54.47 & 6.67 & 1.852 & 0.967 & 18.8--27.2 & 53.27\\
\bottomrule
\end{tabular*}
\end{table}

\begin{figure}[!htbp]
\centering
\includegraphics[width=\linewidth]{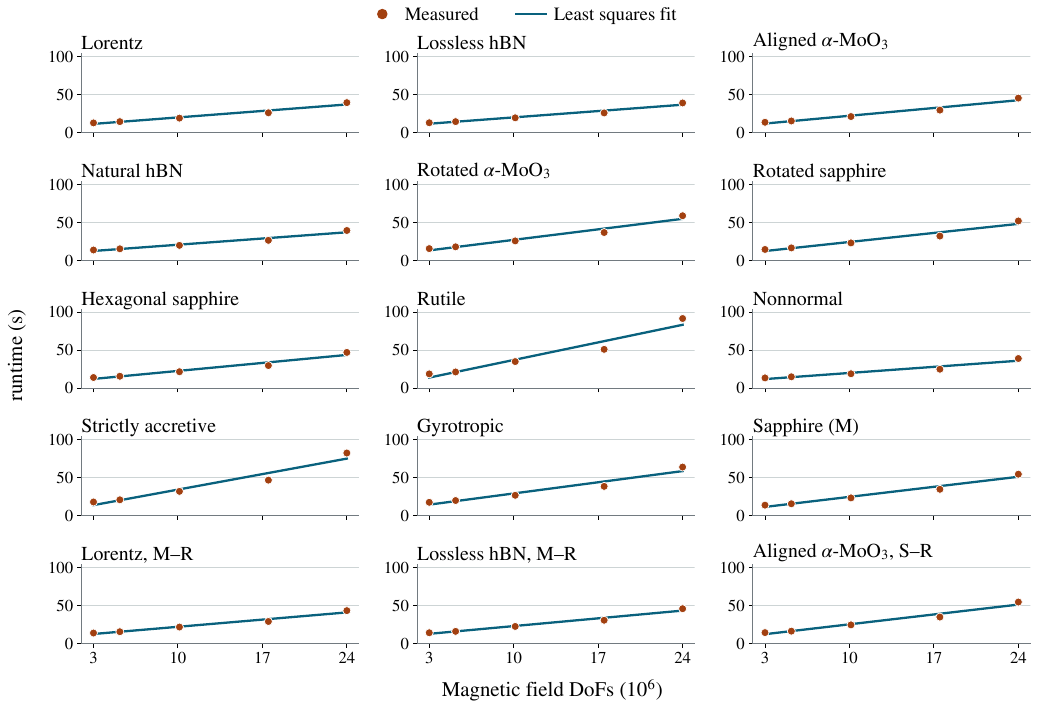}
\caption{Measured runtime and fits from~\eqref{display:experiments:runtime-dofs}. The first eleven panels use~\eqref{display:experiments:small-wave-vector}.}
\label{fig:experiments:runtime-dofs}
\end{figure}

At small $\wnk$, the iteration counts stayed within $15$--$16$ for both hBN models, $15$--$17$ for aligned $\alpha$-MoO$_3$ and $22$--$26$ for rutile. Figure~\ref{fig:experiments:runtime-dofs} gives slopes of $1.147$--$3.300$~s per million DoFs with $R^2\in[0.939,0.971]$. All runtimes lie below the fits at $N=180$ and above them at $N=200$. For rutile, $N=150$ and $180$ both required $25$ iterations and $2{,}049$ FFT pairs at $m_{\max}=32$. The incremental cost per million DoFs was
$$
\frac{\mathrm{runtime}(180)-\mathrm{runtime}(150)}{3(180^3-150^3)/10^6}
\simeq\frac{50.95-34.92}{17.496-10.125}\,\mathrm{s}
\simeq 2.17\,\mathrm{s}<\beta\simeq 3.30\,\mathrm{s}.
$$
The slopes apply to the five grids and capacities tested.
\FloatBarrier

\subsection{Photonic bands}
\label{subsec:experiments:bands}

\begin{figure}[!htbp]
\centering
\begin{minipage}[t]{0.488\linewidth}
\captionsetup{type=figure,justification=centering}
\centering
\includegraphics[width=\linewidth]{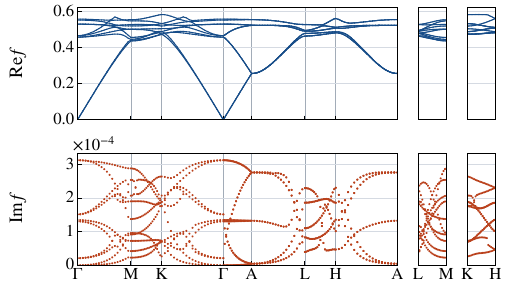}
\caption{Hexagonal sapphire with the parameters in Table~\ref{tab:materials:lossy-parameters}.}
\label{fig:sapphire:bands}
\end{minipage}\hfill
\begin{minipage}[t]{0.488\linewidth}
\captionsetup{type=figure,justification=centering}
\centering
\includegraphics[width=\linewidth]{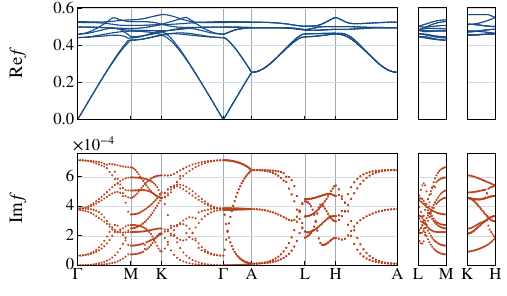}
\caption{Hexagonal sapphire with halved oscillator frequencies and damping.}
\label{fig:bands:al-hex}
\end{minipage}
\end{figure}

\begin{figure}[!htbp]
\centering
\begin{minipage}[t]{0.488\linewidth}
\captionsetup{type=figure,justification=centering}
\centering
\includegraphics[width=\linewidth]{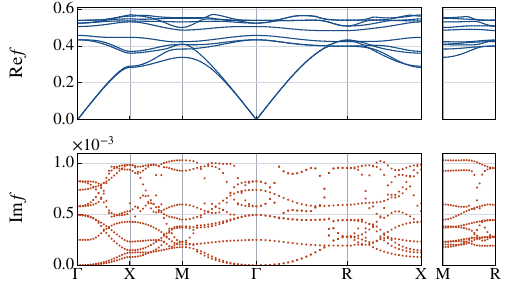}
\caption{Rotated sapphire in the simple cubic cell with halved frequencies and damping.}
\label{fig:bands:al-sc}
\end{minipage}\hfill
\begin{minipage}[t]{0.488\linewidth}
\captionsetup{type=figure,justification=centering}
\centering
\includegraphics[width=\linewidth]{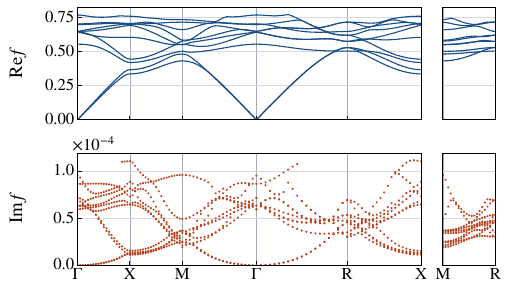}
\caption{Natural hBN in the simple cubic cell with the optic axis along the body diagonal.}
\label{fig:bands:bn-sc}
\end{minipage}
\end{figure}

\begin{figure}[!htbp]
\centering
\begin{minipage}[t]{0.488\linewidth}
\captionsetup{type=figure,justification=centering}
\centering
\includegraphics[width=\linewidth]{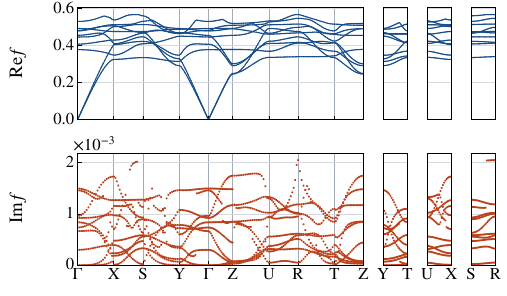}
\caption{Aligned $\alpha$-MoO$_3$ on the orthorhombic lattice.}
\label{fig:bands:mo-orc}
\end{minipage}\hfill
\begin{minipage}[t]{0.488\linewidth}
\captionsetup{type=figure,justification=centering}
\centering
\includegraphics[width=\linewidth]{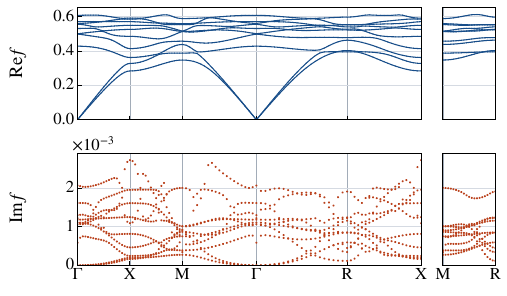}
\caption{Rotated $\alpha$-MoO$_3$ in the simple cubic cell.}
\label{fig:bands:mo-sc}
\end{minipage}
\end{figure}

\begin{figure}[!htbp]
\centering
\begin{minipage}[t]{0.488\linewidth}
\captionsetup{type=figure,justification=centering}
\centering
\includegraphics[width=\linewidth]{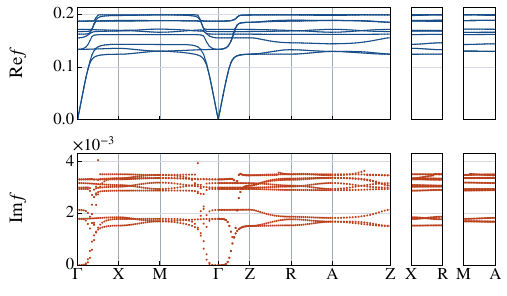}
\caption{Rutile TiO$_2$ on the tetragonal lattice.}
\label{fig:bands:ti-tet}
\end{minipage}\hfill
\begin{minipage}[t]{0.488\linewidth}
\captionsetup{type=figure,justification=centering}
\centering
\includegraphics[width=\linewidth]{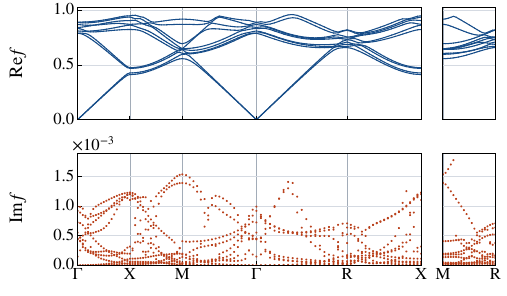}
\caption{The nonnormal dielectric in~\eqref{display:materials:nonnormal}.}
\label{fig:bands:normaltest}
\end{minipage}
\end{figure}

\begin{figure}[!htbp]
\centering
\begin{minipage}[t]{0.488\linewidth}
\captionsetup{type=figure,justification=centering}
\centering
\includegraphics[width=\linewidth]{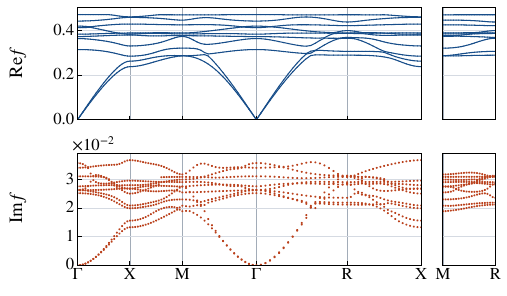}
\caption{The strictly accretive dielectric in~\eqref{display:materials:accretive}.}
\label{fig:bands:accretive}
\end{minipage}\hfill
\begin{minipage}[t]{0.488\linewidth}
\captionsetup{type=figure,justification=centering}
\centering
\includegraphics[width=\linewidth]{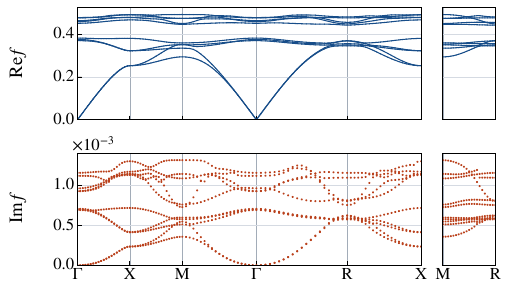}
\caption{The gyrotropic dielectric in~\eqref{display:materials:gyrotropic}.}
\label{fig:bands:gyro}
\end{minipage}
\end{figure}

For the band paths, we take $\sigma=0$ for $\norm{\wnk}_2/(2\pi)<0.42$ and $\sigma=\omega_j$ elsewhere, with $d=11$ for rutile, $7$ for the strictly accretive model and $5$ otherwise. The hexagonal cells use $\Dcal_{0,i}\Dcal_{0,j}^\T\Dcal_{1,j}$ for mixed derivatives with $j\ne i$ in~\eqref{eq:disc:bloch-deriv}. Figures~\ref{fig:sapphire:bands}--\ref{fig:bands:gyro} show ten bands ordered by $|f|$, including two transverse zero limits at $\Gamma$. The maximum residual over $14{,}730$ positive frequencies was $9.998\times10^{-6}$.

For both hexagonal sapphire arrays (Figures~\ref{fig:sapphire:bands} and~\ref{fig:bands:al-hex}), adjacent bands overlap in real frequency. In the rotated simple cubic array (Figure~\ref{fig:bands:al-sc}), the maximum of band five is $0.45756$ and the minimum of band six is $0.48336$, and the separation of $0.02580$ applies only to the sampled path. Figure~\ref{fig:bands:bn-sc} displays the corresponding ten bands for natural hBN.

Figures~\ref{fig:bands:mo-orc}, \ref{fig:bands:mo-sc} and~\ref{fig:bands:ti-tet} show the ten computed bands for aligned and rotated $\alpha$-MoO$_3$ and for rutile. Figures~\ref{fig:bands:normaltest}, \ref{fig:bands:accretive} and~\ref{fig:bands:gyro} show the bands for the nonnormal, strictly accretive and gyrotropic models.
\FloatBarrier

\subsection{Comparison with quasi-Newton and generalized Davidson}
\label{subsec:experiments:materials}

For rotated lossless hBN, we compare ND on a common search space and branch-by-branch QN~+~GD~\cite{paper4} with the same Chebyshev nodes at $d=5$. QN~+~GD updates $\omega^2$ with $m_{\max}=78$. The additive shift of~\cite[Proposition~3.5]{paper4} cancels in the residual at the frozen Ritz value $\theta_j$, giving
\begin{align*}
\vec r_j&=\Kcal_\gamma(\omega)\vec x_j-\theta_j\vec x_j,\\
\vec t_j^{(5)}&=p_4\!\left(\Kcal_\Pcal^{-1}\Kcal_\gamma(0)\right)\Kcal_\Pcal^{-1}\vec r_j.
\end{align*}
QN~+~GD uses $\sigma=0$ throughout. ND uses $\sigma=\omega_j$ on M--R and $\sigma=0$ at small $\wnk$, with $m_{\max}=48$ at $N=120$ and $32$ at $N=150$. For ND, SLEPc solves only the dense companion eigenproblem of order $3k$. Table~\ref{tab:experiments:hbn-methods} compares the complete methods with their respective initial spaces and expansion rules.

\begin{table}[!htbp]
\centering
\caption{Comparison of Chebyshev-preconditioned QN~+~GD and ND for rotated lossless hBN in Figure~\ref{fig:experiments:cells}(a) at $d=5$. Iter counts QN outer updates summed over the ten branches or ND iterations. Every run recovered all ten targets. The two peak memory measurements agree to the precision shown in each row.}
\label{tab:experiments:hbn-methods}
\small
\setlength{\tabcolsep}{3pt}
\begin{tabular*}{\linewidth}{@{\extracolsep{\fill}}llrrr@{\hspace{1em}}rrrr@{}}
\toprule
 & & \multicolumn{3}{c}{M--R} & \multicolumn{3}{c}{Small $\wnk$} & Peak\\
\cmidrule(lr){3-5}\cmidrule(lr){6-8}
$N$ & Method & runtime (s) & Iter & FFT pairs & runtime (s) & Iter & FFT pairs & (GiB)\\
\midrule
\multirow{2}{*}{120} & QN~+~GD & 53.26 & 34.8 & 3,137.4 & 53.56 & 36 & 3,078 & 26.8\\
 & ND & 18.53 & 14.0 & 544.8 & 19.89 & 23 & 786 & 21.0\\
\midrule
\multirow{2}{*}{150} & QN~+~GD & 93.23 & 35.6 & 3,214.8 & 94.42 & 36 & 3,143 & 54.9\\
 & ND & 23.16 & 16.8 & 620.8 & 28.07 & 26 & 876 & 31.1\\
\bottomrule
\end{tabular*}
\end{table}

Relative to QN~+~GD, ND reduced runtime by factors of $2.69$ to $4.03$ and FFT counts by factors of $3.59$ to $5.76$. At $N=150$, peak board memory fell from $54.9$ to $31.1$~GiB. On M--R at this grid size, QN~+~GD averaged $35.6$ frozen solves, $113.8$ inner Davidson iterations and $475.6$ corrected residuals per point. ND corrected $94.0$ residuals in $16.8$ iterations per point.
\FloatBarrier
\subsection{Accuracy test}
\label{subsec:experiments:accuracy}

We assess the same-side interpolation of Section~\ref{subsec:disc:crossdof} on a layered medium for which a transfer matrix gives reference frequencies and fields. Natural hBN or sapphire occupies $0\le (x_1+x_2)\bmod 1<1/2$, with vacuum in the other half. We use the parameters in Table~\ref{tab:materials:lossy-parameters}, the optic axis $\vec c=(1,1,1)^\T/\sqrt3$, the wave vector $\wnk=(\pi/2,\pi/2,0)^\T$ and fourth-order differences. The curl of $\vec H=(0,0,H^3(x_1+x_2))^\T$ is perpendicular to $\vec c$.

Along the normal coordinate $t=(x_1+x_2)/\sqrt2$, each layer has thickness $1/(2\sqrt2)$. The third component $H$ of the quasi-periodic field $\vec H^{\mathrm{qp}}$ satisfies $H''+\omega^2\varepsilon H=0$ in a layer of transverse permittivity $\varepsilon$. The interface conditions preserve $H$ and $\varepsilon^{-1}H'$. With $\theta=\omega\sqrt{\varepsilon}/(2\sqrt2)$, their transfer matrix is
\begin{align}
\label{display:experiments:layer-transfer}
M(\varepsilon)=
\begin{pmatrix}
\cos\theta & \sqrt{\varepsilon}\sin\theta/\omega\\
-\omega\sin\theta/\sqrt{\varepsilon} & \cos\theta
\end{pmatrix}.
\end{align}
The translation $(1/2,1/2,0)^\T$ across both layers gives the Bloch multiplier $\exp(\imagunit\pi/2)=\imagunit$. Since $\det M(\varepsilon)=1$ in~\eqref{display:experiments:layer-transfer}, the other multiplier is $\imagunit^{-1}$. Expanding the half-trace $\tfrac12\tr(M(1)M(\varepsilon_1))=\tfrac12(\imagunit+\imagunit^{-1})=0$ gives the reference equation
\begin{align}
\label{display:experiments:layered}
\cos\frac{\omega}{2\sqrt{2}}\cos\frac{\omega\sqrt{\varepsilon_1}}{2\sqrt{2}}
-\frac{\varepsilon_1+1}{2\sqrt{\varepsilon_1}}\sin\frac{\omega}{2\sqrt{2}}\sin\frac{\omega\sqrt{\varepsilon_1}}{2\sqrt{2}}=0.
\end{align}
Here, $\varepsilon_1(\omega)$ denotes the transverse permittivity in~\eqref{display:materials:lossy-tensors}. For each material and interpolation, the fitted order $\nu$ is the slope in the least squares fit
\begin{align}
\label{display:experiments:fitted-order}
(\alpha,\nu)=\operatorname*{arg\,min}_{A,v\in\Rbb}
\sum_{N\in\{100,120,150,180,200\}}
\bigl(\log\mathrm{err}_N-A-v\log(1/N)\bigr)^2.
\end{align}
For the three roots $\omega_j$ of~\eqref{display:experiments:layered} with $0<\re\omega_j<2\pi$ and $|\Imag\omega_j|<0.1$ and their approximations $\omega_{j,h}$, we use $\mathrm{err}_N=\max_{1\le j\le3}|\omega_{j,h}-\omega_j|$.

At each computed frequency we recover $\vec H_h$ from~\eqref{eq:disc:grid-nep}, match its norm and phase to the exact magnetic face averages and obtain $\vec E_h$ by~\eqref{display:disc:electric-field}. Table~\ref{tab:experiments:edge-averages} reports the three-mode mean of the error in Proposition~\ref{prop:disc:same-side} relative to the weighted sum of absolute edge averages. We use this mean as $\mathrm{err}_N$ in~\eqref{display:experiments:fitted-order} and compare the fitted orders for the electric field and the frequencies.

\begin{table}[!htbp]
\centering
\caption{Relative $L^1$ errors on material $x$-edges and fitted orders for fields and frequencies.}
\label{tab:experiments:edge-averages}
\small
\setlength{\tabcolsep}{3pt}
\begin{tabular*}{\linewidth}{@{\extracolsep{\fill}}llrrrrrrr@{}}
\toprule
& & \multicolumn{5}{c}{Field error ($10^{-4}$) at grid size $N$} & \multicolumn{2}{c}{Fitted order}\\
\cmidrule(lr){3-7}\cmidrule(l){8-9}
Material & Interpolation & $100$ & $120$ & $150$ & $180$ & $200$ & Field & Frequency\\
\midrule
\multirow{2}{*}{Natural hBN} & Original & 8.6695 & 7.2702 & 5.8636 & 4.9178 & 4.4416 & 0.965 & 1.05\\
 & Same side & 3.5755 & 2.5135 & 1.6275 & 1.1386 & 0.92555 & 1.950 & 2.32\\
\midrule
\multirow{2}{*}{Sapphire} & Original & 4.2990 & 3.3011 & 2.4252 & 1.9070 & 1.6669 & 1.366 & 0.95\\
 & Same side & 2.3253 & 1.6104 & 1.0280 & 0.71283 & 0.57699 & 2.011 & 2.34\\
\bottomrule
\end{tabular*}
\end{table}
\FloatBarrier
With face-average normalization, same-side interpolation reduced the electric-field error for all three modes on each grid for both materials. Table~\ref{tab:experiments:edge-averages} gives fitted orders of $1.950$ and $2.011$ for the fields and $2.32$ and $2.34$ for the frequencies. Proposition~\ref{prop:disc:same-side} estimates the interpolation error under assumptions on the curl samples. The frequency orders are empirical. When we normalized both magnetic fields by setting $H^3=1$ at the interface $x_1+x_2=0$, the field-error comparison reversed for sapphire on all five grids.
\FloatBarrier

\Needspace{7\baselineskip}
\section{Conclusions}
\label{sec:conclusion}

Our block nonlinear Davidson method retains $\eta(\omega)$ in the local NEP and the full Ritz residuals. All active branches share a static Chebyshev recurrence that costs $d-1$ FFT pairs per field and requires no inner products.

Corollary~\ref{cor:solver:explicit-factor} separates the polynomial, material and mass terms in the residual bound. For the lowest simple Hermitian root, Theorem~\ref{thm:solver:lowest-root} quantifies how the degree and relative spectral gap affect the local rate. At small $\wnk$, the modewise shift alone saved $33.9\%$ of the FFT pairs for rotated lossless hBN at $N=150$.

The fastest degree need not minimize FFT work. For Lorentz at small $\wnk$, increasing $d$ from $2$ to $4$ raised the FFT count from $515$ to $595$ but reduced runtime from $29.63$ to $23.76$~s. The runtime model predicted five of the seven measured minima. At $d=5$ on rotated lossless hBN, ND ran $2.69$--$4.03$ times as fast as QN~+~GD under their respective solver settings.

\bibliographystyle{plain}
\bibliography{ref}

\end{document}